\documentclass[generic,preprint]{imsart}
\RequirePackage{natbib}

\startlocaldefs

\usepackage{amssymb,amsmath,amsfonts,amsthm,amscd,amstext,mathtools,color,graphicx}
\usepackage[utf8]{inputenc}
\usepackage{xspace,enumerate}
\usepackage{graphicx}
\usepackage[pdftex]{hyperref}
\usepackage{indentfirst}

\usepackage{color}
\usepackage[charter]{mathdesign}
\usepackage{subcaption}

\usepackage[a4paper,scale={0.72,0.74},marginratio={1:1},footskip=7mm,headsep=10mm]{geometry}

\numberwithin{equation}{section}

\newtheorem{theorem}{Theorem}[section]
\newtheorem{claim}[theorem]{Claim}
\newtheorem{lemma}[theorem]{Lemma}
\newtheorem{proposition}[theorem]{Proposition}
\newtheorem{corollary}[theorem]{Corollary}
\newtheorem{remark}[theorem]{Remark}
\newtheorem{definition}[theorem]{Definition}

\newtheorem{assumption}[theorem]{Assumption}

\long\def\xcom#1{}

\newcommand{\gep}{\epsilon}

\newcommand{\cC}{{\ensuremath{\mathcal C}} }
\newcommand{\cD}{{\ensuremath{\mathcal D}} }
\newcommand{\cE}{{\ensuremath{\mathcal E}} }

\newcommand{\cL}{{\ensuremath{\mathcal L}} }

\newcommand{\cQ}{{\ensuremath{\mathcal Q}} }
\newcommand{\cR}{{\ensuremath{\mathcal R}} }

\newcommand{\cT}{{\ensuremath{\mathcal T}} }

\newcommand{\cW}{{\ensuremath{\mathcal W}} }

\newcommand{\R}{\mathbb{R}}

\newcommand{\Z}{\mathbb{Z}}
\newcommand{\N}{\mathbb{N}}

\def\bs{\boldsymbol}

\newcommand\bP{\ensuremath{\bs{\mathrm{P}}}}
\newcommand\bE{\ensuremath{\bs{\mathrm{E}}}}

\newcommand{\ind}{{\sf 1}}

\renewcommand{\epsilon}{\varepsilon}

\def\ddd{\mathrm{d}}
\def\eee{\mathrm{e}}

\newenvironment{myitemize}{\begin{list}{$\bullet$}
{
\setlength{\itemsep}{0.4em}
\setlength{\topsep}{0.5em}
\setlength\leftmargin{2.45em}
\setlength\labelwidth{2.05em}
\setlength{\labelsep}{0.4em}
}
}
{\end{list}}

\renewenvironment{itemize}{
\begin{myitemize}}
{\end{myitemize}}

\newcommand{\be}[1]{\begin{equation}\label{#1}}
\newcommand{\ee}{\end{equation}}

\newcommand{\bl}[1]{\begin{lemma}\label{#1}}
\newcommand{\el}{\end{lemma}}

\newcommand{\br}[1]{\begin{remark}\label{#1}}
\newcommand{\er}{\end{remark}}

\newcommand{\bt}[1]{\begin{theorem}\label{#1}}
\newcommand{\et}{\end{theorem}}

\newcommand{\bd}[1]{\begin{definition}\label{#1}}
\newcommand{\ed}{\end{definition}}

\newcommand{\bcl}[1]{\begin{claim}\label{#1}}
\newcommand{\ecl}{\end{claim}}

\newcommand{\bp}[1]{\begin{proposition}\label{#1}}
\newcommand{\ep}{\end{proposition}}

\newcommand{\bc}[1]{\begin{corollary}\label{#1}}
\newcommand{\ec}{\end{corollary}}

\newcommand{\bpr}{\begin{proof}}
\newcommand{\epr}{\end{proof}}

\newcommand{\bi}{\begin{itemize}}
\newcommand{\ei}{\end{itemize}}

\endlocaldefs

\begin{document}

\begin{frontmatter}
\title{Collapse transition for a three-dimensional\\
partially directed polymer}
\runtitle{Polymer collapse}

\begin{abstract}
We consider a three-dimensional polymer in a poor solvent. Polymers are partially directed self-avoiding walks. Each pair of non-consecutive nearest-neighbour monomers contributes a negative energy to the interaction Hamiltonian. The interaction strengths are $\alpha \in [0,\infty)$ for monomers in different hyperplanes and $\beta \in [0,\infty)$ for monomers in the same hyperplane. We derive a variational formula for the excess free energy per monomer $\tilde f(\alpha,\beta)$, and prove that there is a collapse transition between an extended phase $\cE = \{(\alpha,\beta) \in [0,\infty)^2\colon\,\tilde f(\alpha,\beta)>0\}$ and a collapsed phase $\cC = \{(\alpha,\beta) \in [0,\infty)^2\colon\,\tilde f(\alpha,\beta)=0\}$. We identify the qualitative shape of the critical curve separating the two phases, and obtain some information on the typical behaviour of the polymer in each of the two phases. We derive quantitative bounds on the critical curve, and show that the phase transition is first order for small enough $\alpha$. We further argue that the extended phase splits into two subphases, $\cE = \cE_1 \cup \cE_2$, for which the behaviour of the polymer in the hyperplanes is different. Our paper is the first to develop a full mathematical picture of the collapse transition in a three-dimensional polymer model.
\end{abstract}

\author{\fnms{Frank} \snm{den Hollander}\ead[label=e1]{denholla@math.leidenuniv.nl}}
\address{Mathematisch Instituut, Universiteit Leiden\\
Einsteinweg 55, 2333 CC, Leiden, The Netherlands\\ \printead{e1}
}

\author{\fnms{Nicolas} \snm{Pétrélis}\ead[label=e2]{nicolas.petrelis@univ-nantes.fr}}
\address{Laboratoire de Math\'ematiques Jean Leray UMR 6629\\
Universit\'e de Nantes, 2 Rue de la Houssini\`ere\\
BP 92208, F-44322 Nantes Cedex 03, France\\ \printead{e2}
}

\runauthor{F. den Hollander, N. P\'etr\'elis}

\footnote{This paper was written without the help of AI. Claude was asked to check for mathematical correctness and to assist with certain technical details.}



\medskip
\today

\end{frontmatter}


\tableofcontents



\section{Motivation and outline}
\label{sec:intro}


\paragraph{Polymers.}

Polymers are long chains of monomers that interact with each other. They are challenging objects to analyse, because they can form elaborate spatial structures with intricate scaling properties. Random polymers are polymers for which both the interactions and the spatial structures are random. For an overview on a range of \emph{mathematical} models -- incorporating the effects of adsorption or pinning at an interface, self-attraction or self-repulsion between the monomers when they come close to each other, and electrical charges on the monomers with a Coulomb interaction -- the reader is referred to the monographs \cite{cf:Gia}, \cite{cf:dH} and the summer school proceedings \cite{CHP12}. In the present paper we focus on \emph{polymer collapse}: the phenomenon where, due to self-attraction between the monomers, the polymer can switch from an \emph{extended phase} (in which it has an `elongated' shape) to a \emph{collapsed phase} (in which it has a `rolled-up' shape).


\paragraph{Polymer collapse.}

Polymer collapse has been studied extensively in the literature. Rigorous results have been obtained within two  frameworks. The first framework consists in modelling the configurations of the polymer by self-avoiding walk trajectories. The self-avoiding feature allows one to take into account the so-called excluded-volume effect of real-world polymers. However, self-avoiding walks are mathematically very difficult to handle. This is why different geometric restrictions have been employed to make models more tractable. Key references in this direction are \cite{S86}, \cite{F90}, \cite{BOVY90}, \cite{BOW90}, \cite{BGW92}, \cite{OPB93}, \cite{BDL09}, \cite{BI15}, \cite{PT17}, \cite{HH17}, \cite{BSW17}. The second framework consists in modelling the configurations of the polymer by simple random walk trajectories, without geometric and self-avoidance restrictions. This is the case, for instance, in \cite{vdHK01} with a weakly-repulsive self-avoiding walk, or in \cite{BY19} with a continuous-time simple random walk whose trajectories are penalised proportionally to the length of their boundary.

For a two-dimensional partially directed self-avoiding model, detailed results were derived in \cite{NGP13}, \cite{CNGP13}, \cite{CP19}. In particular, a full description was given of the \emph{phase diagram} (i.e., the range of interaction parameters for which the polymer is in the extended phase, respectively, the collapsed phase), of the \emph{critical behaviour} (i.e., the scaling of the free energy near the critical curve), and of the \emph{typical configurations} (i.e., the law of the shape of the polymer chain inside each of the two phases and at the critical curve). Moreover, in \cite{CP15} and \cite{LP22} a sharp asymptotics of the partition function was derived inside each of the two phases and at the critical curve. The goal of the present paper is to extend part of these results to \emph{three dimensions}. The extension from two to three dimensions comes with extra technical difficulties, which need to be overcome. Our main tools are rooted in large deviation theory, the spectral theory of non-negative matrices, and combinatorics. Our paper is the first to develop a \emph{full mathematical picture} of the collapse transition in a three-dimensional polymer model.


\paragraph{Outline.}

In Section~\ref{sec:IPDSAW} we define our model. In Section~\ref{sec:RWFE} we write down representations for the two-dimensional and three-dimensional partition functions that are the backbone of the model. In Section~\ref{sec:main} we state our main theorems. In Section~\ref{sec:disc} we discuss these theorems. Sections~\ref{sec:LDP}--\ref{sec:order} are devoted to their proofs.


\section{Model}
\label{sec:IPDSAW}

\noindent
In this section we define our model. We first specify the set of allowed trajectories for the polymer. After that we specify the interactions and write down the partition function. The free energy and an underlying Markovian structure, which will be crucial for the analysis of the phase diagram, are introduced in Section~\ref{sec:RWFE}.


\paragraph{Trajectories.}
Let $(e_1,e_2,e_3)$ be the canonical basis of $\R^3$. Consider the set of trajectories of length $L\in \N$ on $\N\times \Z^2$ defined as follows. A trajectory visits in total $r$ hyperplanes ($1\leq r\leq L$) consecutively. It starts from the origin in the hyperplane $\{0\} \times \Z^2$ and follows a $(1+1)$-dimensional \emph{partially directed self-avoiding walk} (PDSAW) with preferential direction $e_2$, until it takes a step parallel to $e_1$ and enters the second hyperplane $\{1\}\times \Z^2$. There it follows a $(1+1)$-dimensional PDSAW with preferential direction $-e_2$, and so on.

\begin{figure}[htbp]
\begin{center}
\vspace{-0.6cm}
\includegraphics[width=1\linewidth]{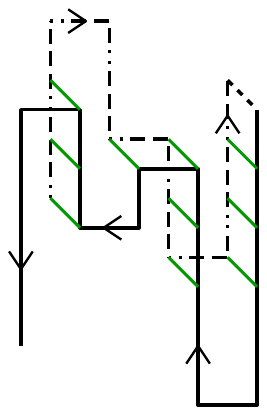}
\vspace{-15cm}
\end{center}
\vspace{-0.5cm}
\caption{Example of a three-dimensional trajectory in two consecutive hyperplanes. The two-dimensional trajectory in the first hyperplane is indicated by the dashed line, the one in the second hyperplane by the drawn line. The green perpendicular bonds represent the self-touchings between the hyperplanes that each contribute $\alpha$ to the Hamiltonian.}
\label{fig:polymer3}
\end{figure}

\begin{enumerate}
\item
\emph{Admissible two-dimensional trajectories.}
A $(1+1)$-dimensional trajectory of length $t\in \N$ can be described by a sequence of $N\in \{1,\dots, t\}$ oriented vertical stretches $\ell=(\ell_1,\dots,\ell_N)\in \Z^N$, separated by $N-1$ steps in the preferential direction and ending with one step parallel to $e_1$ to reach the next hyperplane.  We call $N$ the extension of the trajectory.  Once the preferential direction of the trajectories in a hyperplane is fixed, the set of all admissible trajectories in that hyperplane is
\be{defO}
\Omega := \bigcup_{t \in \N} \Omega_t := \bigcup_{t \in \N} \bigcup_{N \in \N} \cL_{N,t},
\ee
where
\begin{equation}
\label{defLL}
\textstyle\mathcal{L}_{N,t} := \left\{\begin{array}{ll}
\bigl\{\ell \in\mathbb{Z}^N\colon\,
\sum_{n=1}^N|\ell_n|+N=t\bigr\}, &t \geq N,\\[0,2cm]
\emptyset,  &1 \leq t < N.
\end{array}
\right.
\end{equation}
With the present notation, $\ell\in \cL_{N,t}$ contains the step parallel to $e_1$ that reaches the next hyperplane, so that its total length $|\ell |$, i.e., its total number of steps, equals $|\ell_1|+\dots+|\ell_N|+N$ rather than $|\ell_1|+\dots+|\ell_N|+N-1$. (See Fig.~\ref{fig:polymer2}.)

\begin{figure}[htbp]
\begin{center}
\vspace{-.4cm}
\includegraphics[width=0.4\linewidth]{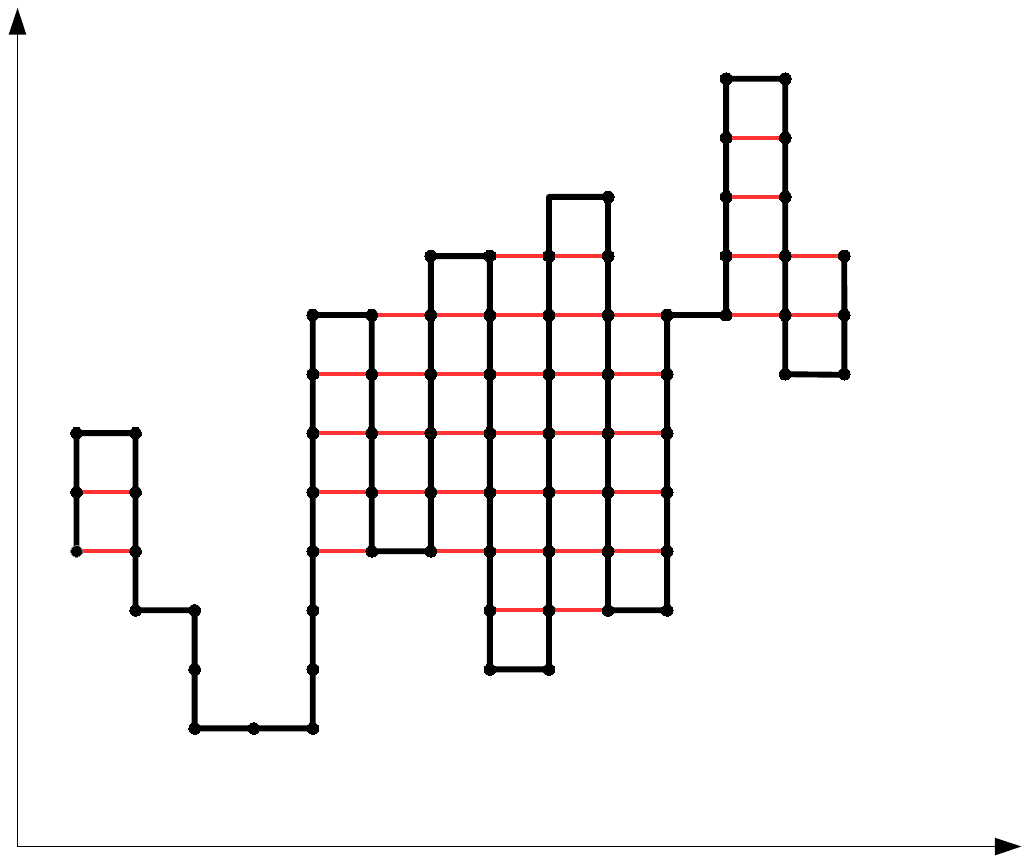}
\vspace{-3.5cm}
\end{center}
\caption{Example of a two-dimensional trajectory in $\cL_{15,74}$. The red horizontal bonds represent the self-touchings that each contribute $\beta$ to the Hamiltonian.}
\label{fig:polymer2}
\end{figure}

\smallskip
For $\ell\in \Omega$, we denote by $N_\ell$ the extension of $\ell$, i.e.,
\begin{equation}
\ell \in \cL_{N_\ell, |\ell|},
\end{equation}
and we let $S(\ell)$ be the set of sites visited by $\ell$. Note that in $S(\ell)$ we do not take into account the site of the next hyperplane that is reached by $\ell$ after its very last step. Thus, for $1\leq N\leq t$ we associate with every $\ell\in \cL_{N,t}$ the subset of $\Z^2$ defined by
\be{defaltSell}
S(\ell ) := \bigcup_{j=0}^{{N_\ell-1}} \{j\} \times \big\{\ell_{[1,j]}\wedge \ell_{[1,j+1]},\dots, \ell_{[1,j]}\vee \ell_{[1,j+1]}\big\},
\ee
where $\ell_{[1,0]}=0$ and $\ell_{[1,j]}=\ell_1+\dots+ \ell_j$ for $1\leq j\leq N$. Note that with the present notation
\be{equalsitestep}
|S(\ell)|=|\ell|.
\ee
For $\ell\in \cL_{N,t}$ we also set
\be{ellret}
\tilde \ell := (-\ell_N, -\ell_{N-1},\dots,-\ell_1),
\ee
which corresponds to the trajectory $\ell$ seen from the endpoint. Note that $S(\tilde \ell)$ is simply the set of sites visited by $\ell$ when its endpoint is attached to the origin of $\Z^2$ and its preferential direction is reversed. Clearly, 
\be{tildeellrel}
\tilde{\tilde\ell}=\ell, \qquad N_{\tilde\ell}=N_\ell, \qquad |\tilde\ell|=|\ell|, 
\ee
and we put $\tilde\emptyset:=\emptyset$.
\item
\emph{Admissible three-dimensional trajectories.}
For $L\in \N$, let $\cW_L$ denote the set of \emph{admissible three-dimensional trajectories}. For notational convenience we assume that a trajectory in $\cW_L$ ends with a step parallel to $e_1$, and that the hyperplane reached after this last step is not counted as visited by the trajectory. We partition $\cW_L$ according to the number $r$ of hyperplanes visited, the numbers $(t_1,\dots,t_r):=\mathbf{t}$ of steps made in the successive hyperplanes visited, and the respective extensions $(N_1,\dots,N_r):={\mathbf{N}}$, i.e.,
\be{decomp3d}
\cW_L = \bigcup_{1\leq r\leq L} \bigcup_{\mathbf{t}\in \cT_{r,L}}\  \bigcup_{ \mathbf{N}\in \N^r}  O(r,  \mathbf{N}, \mathbf{t}),
\ee
where, for $1 \leq r\leq L$,
\be{defTrl}
\cT_{r,L} := \big\{\mathbf{t}\in \N^r\colon\, t_1+\dots+t_r=L\big\},
\ee
and, for $\mathbf{N}\in \N^r$ and  $\mathbf{t}\in \N^r$,
\be{deffamtraj}
O(r,\mathbf{N},\mathbf{t}) := \big\{(\ell^1,\dots,\ell^r)\colon \ell^j \in \cL_{N_j,t_j}, 1 \leq j \leq r\big\}.
\ee
(See Fig.~\ref{fig:polymer3}.)
\end{enumerate}

\paragraph{Interactions.}

We next define our \emph{interacting partially directed self-avoiding walk} (IPDSAW). We distinguish between two types of self-interaction:
\begin{enumerate}
\item
\emph{Interactions within hyperplanes}. Within a given hyperplane the trajectory follows a PDSAW labelled by $\ell\in \Omega$. Such a PDSAW performs a self-touching each time it visits a pair of non-consecutive sites at distance $1$ from each other. The coupling parameter $\beta \in [0,\infty)$ allows us to tune the strength of this interaction, so that the energy associated with a given $\ell \in \cL_{N,t}$ in a hyperplane is
\be{enerhyp}
\beta H(\ell) := \beta \sum_{i=1}^{N-1}(\ell_i\;\tilde{\wedge}\;\ell_{i+1}),
\ee
where
\begin{equation}
x\, \tilde\wedge\, y=\begin{dcases*}
|x| \wedge |y|, & if $xy<0$,\\
0, & otherwise.
 \end{dcases*}
\end{equation}
Note that $x\, \tilde\wedge\, y$ is also equal to
\be{}
x\, \tilde\wedge\, y = \tfrac{1}{2}(|x|+|y|-|x+y|),
\ee
so that for $\ell \in \cL_{N,t}$ we obtain (with the convention that $\ell_0=\ell_{N+1}=0$ for every $\ell \in \cL_{N,t}$)
\be{usualtrans}
H(\ell) = \sum_{i=0}^N |\ell_i| -\tfrac{1}{2}\sum_{i=0}^{N} |\ell_i+\ell_{i+1}|
= t-N-\tfrac{1}{2}\sum_{i=0}^{N} |\ell_i+\ell_{i+1}|.
\ee
\item
\emph{Interactions between hyperplanes}. Self-touchings can also occur between two consecutive hyperplanes. An inter-hyperplane self-touching corresponds to a pair of sites at distance $1$ from each other belonging to two consecutive hyperplanes that are not visited consecutively by a trajectory in $\cW_L$. Suppose that the trajectory follows $\ell\in\Omega$ in a given hyperplane and $\ell'\in\Omega$ in the next hyperplane. The trajectory $\ell'$ starts at the site facing the endpoint of $\ell$ and runs in the opposite preferential direction. Hence, in the frame in which $\ell'$ is drawn according to \eqref{defaltSell}, the sites visited by $\ell$ form the set $S(\tilde\ell)$ (recall \eqref{ellret}). The coupling parameter $\alpha \in [0,\infty)$ allows us to tune the strength of this interaction, so that the energy associated with $\ell,\ell'\in \Omega$ is
\be{enerhyp2}
\alpha\, H(\ell ,\ell') := \alpha\, |S(\tilde\ell) \cap S(\ell')|-\alpha,
\ee
where we subtract $\alpha$ because the last site visited in a hyperplane and the first site visited in the next hyperplane do not give a self-touching, since they are visited consecutively. Since $|S(\tilde\ell)|=|S(\ell)|$, we have
\be{defS}
|S(\tilde\ell) \cap S(\ell')| = \tfrac{1}{2} (|S(\ell)|+ |S(\ell')|)-\tfrac{1}{2} |S (\tilde\ell) \Delta\, S( \ell')|,
\ee
where $\Delta$ denotes symmetric difference for sets. Note that $H(\ell,\ell')$ is in general not symmetric in $\ell,\ell'$, but it satisfies the reversibility relation
\be{revrel}
H(\ell,\ell') = H(\tilde\ell',\tilde\ell), \qquad \ell,\ell'\in\Omega,
\ee
because $\tilde{\tilde\ell}=\ell$ for every $\ell\in\Omega$. This reflects the fact that the same pair of consecutive hyperplanes may be traversed in either direction.
\end{enumerate}


\paragraph{Polymer measure.}

With the decomposition of $\cW_L$ in \eqref{decomp3d}, we associate with every $\bs{\ell} \in \cW_L$ an energy $H_{\alpha,\beta}(\bs{\ell})$ obtained by summing the interactions in \eqref{enerhyp} and \eqref{enerhyp2}. Thus, for $r\leq L$, $\mathbf{t}\in \cT_{r,L}$, $\mathbf{N}\in \N^r$ and $\bs{\ell}=(\ell^1,\dots,\ell^r)\in O(r,\mathbf{N},\mathbf{t})$,
\be{Hamilt}
H_{\alpha,\beta}(\bs{\ell}) := \beta \sum_{j=1}^{r} H(\ell^j) + \alpha \sum_{j=1}^{r-1} H(\ell^j ,\ell^{j+1}).
\ee
The \emph{polymer measure} $\bP_{L}^{\alpha,\beta}$ may now be defined as a probability measure on $\cW_L$, namely,
\begin{equation}
\bP_{L}^{\alpha,\beta}(\bs{\ell}):=\frac{\eee^{H_{\alpha,\beta}(\bs{\ell})}}{Z^3_{L,\alpha,\beta}},\quad \bs{\ell}\in \cW_L,
\end{equation}
where the normalising partition function $Z^3_{L,\alpha,\beta}$ is given by
\begin{align}
\label{deff}
Z^3_{L,\alpha,\beta} &:= \sum_{\bs{\ell} \in \cW_L}\, \eee^{H_{\alpha,\beta}(\bs{\ell})}
= \sum_{r=1}^L\ \sum_{ \mathbf{t}\in \cT_{r,L}}\  \sum_{ \mathbf{N}\in \N^r} \
\sum_{(\ell^1,\dots,\ell^r) \in O(r,\mathbf{N},\mathbf{t})} \  \prod_{j=1}^{r} \eee^{\beta H(\ell^j)} \
\prod_{j=1}^{r-1} \eee^{\alpha H(\ell^j ,\ell^{j+1})}.
\end{align}


\section{Random walk representations and free energies}
\label{sec:RWFE}

\noindent
In Section~\ref{sec:RWrepr} we derive a tractable expression for the partition function of the two-dimensional IPDSAW of length $t\in \N$ with interaction strength $\beta$. In Section~\ref{sec:threeIPDSAW} we use this to compute the free energy of the three-dimensional IPDSAW of length $L \in \N$ and interaction strengths $\alpha,\beta$.


\subsection{Inside a hyperplane: two-dimensional}
\label{sec:RWrepr}

\noindent
Recall \eqref{defO}, and set
\be{partfunplan}
Z^2_{t,\beta} = \sum_{\ell \in \Omega_t} \eee^{\beta H(\ell)}
= \sum_{N=1}^t \sum_{\ell\in \cL_{N,t}} \eee^{\beta H(\ell)}.
\ee
Let $(V_{i+1}-V_i)_{i\geq 0}$ be an i.i.d.\ sequence of random variables satisfying $V_0=0$ and
\be{defPbeta}
\bP_\beta(V_1=x):=\frac{\eee^{-\frac{\beta}{2} |x|}}{c_\beta}, \qquad  x \in \Z,
\ee
with
\be{cbetadef}
c_\beta :=\frac{1+\eee^{-\beta/2}}{1-\eee^{-\beta/2}}.
\ee
Denote by $G_N(V)$ the geometric area swept by the $V$ trajectory after $N$ steps, i.e.,
\be{defGN}
G_N(V) :=\sum_{i=1}^{N} |V_i|.
\ee
Set
\be{Gammabetadef}
\Gamma_\beta=c_\beta\eee^{-\beta}
\ee
and use \eqref{usualtrans} to rewrite \eqref{partfunplan} as
\be{partfunplan2}
Z^2_{t,\beta} = c_\beta \eee^{\beta t} \sum_{N=1}^t \Gamma_\beta^N \sum_{\ell \in \cL_{N,t}}
\prod_{j=0}^N \frac{\eee^{-\frac{\beta}{2}  |\ell_j+\ell_{j+1} |}}{c_\beta},
\ee
where every trajectory $\ell \in \cL_{N,t}$ has been assigned two stretches of length $0$, indexed by $0$ and $N+1$, i.e.,  $\ell_0=\ell_{N+1}=0$. For every $N\in \N$, the map
\begin{equation}
\begin{aligned}
T_N \colon \cL_{N,t}
&\to \big\{(V_i)_{i=0}^{N+1}\colon\,  V_0=V_{N+1}=0, G_N(V)=t-N\big\}\\
(\ell_i)_{i=0}^{N+1} &\mapsto ( (-1)^{i-1} \ell_i)_{i=0}^{N+1},
\end{aligned}
\end{equation}
is one-to-one and therefore, for $\beta>0$,
\be{partfunplan3}
Z^2_{t,\beta} = \eee^{\beta t}\, \tilde Z^2_{t,\beta},
\qquad
\tilde Z^2_{t,\beta} := c_\beta \sum_{N=1}^t \Gamma_\beta^N \bP_\beta(V_{N+1}=0, G_N(V)=t-N).
\ee
(For $\beta=0$ we have $c_0=\infty$, and we simply put $\tilde Z^2_{t,0}:=Z^2_{t,0}=|\Omega_t|$. All formulas below that involve $c_\beta$, $\Gamma_\beta$ or the random walk $V$ are meant for $\beta>0$.)

\begin{definition}{\bf [Two-dimensional free energy]}
The free energy of the two-dimensional IPDSAW is defined as
\be{}
f(\beta) := \lim_{t\to\infty} \frac{1}{t} \log Z^2_{t,\beta}.
\ee
The excess free energy is defined as
\be{fetwo}
\tilde f(\beta) := f(\beta)-\beta = \lim_{t\to\infty} \frac{1}{t} \log \tilde Z^2_{t,\beta}.
\ee
\end{definition}

\begin{definition}{\bf [Two-dimensional phase transition]}
\label{phase transition two}
The parameter space $[0,\infty)$ can be partitioned into an extended phase $\cE^{\rm 2D}$ and a collapsed phase $\cC^{\rm 2D}$, defined as
\begin{equation}
\begin{aligned}
\cE^{\rm 2D} &:= \{\beta\in [0,\infty)\colon\, \tilde f(\beta)>0\}, \\
\cC^{\rm 2D} &:= \{\beta\in [0,\infty)\colon\, \tilde f(\beta)=0\}.
\end{aligned}
\end{equation}
\end{definition}

\noindent
As shown in \cite[Theorem 1.3]{NGP13},
\be{}
\begin{aligned}
\cE^{\rm 2D} &= [0,\beta_c^*),\\
\cC^{\rm 2D} &= [\beta_c^*,\infty),
\end{aligned}
\ee
where $\beta_c^* \in (0,\infty)$ is the unique solution of the equation $\Gamma_\beta=1$. As shown in \cite[Theorem A]{CNGP13}, on the set $\cE^{\rm 2D}$ the excess free energy $\tilde f(\beta)$ is the unique solution $\gamma$ of the equation
\be{solgranca}
\log \Gamma_\beta-\gamma+h_\beta(\gamma) = 0
\ee
with
\be{}
h_\beta(\gamma) := \lim_{N\to \infty} \frac{1}{N}\log \bE_\beta \big(\eee^{-\gamma G_N(V)} \, \ind_{\{V_{N+1}=0\}}\big),
\ee
where the indicator can be removed without affecting $\tilde f(\beta)$. Below we use the Laplace transform
\be{defPhi}
\Phi_\beta(s) := \sum_{t\in\N} \tilde Z^2_{t,\beta}\,\eee^{-st}
= c_\beta \sum_{N\in\N} \big[\Gamma_\beta \eee^{-s}\big]^N\,\bE_\beta\big(\eee^{-sG_N(V)}\,\ind_{\{V_{N+1}=0\}}\big),
\qquad s\in\R,
\ee
which is finite for $s>\tilde f(\beta)$ and infinite for $s<\tilde f(\beta)$.


\subsection{Between hyperplanes: three-dimensional}
\label{sec:threeIPDSAW}


\paragraph{Partition sum and free energy.}

Recall the definitions (\ref{defO}--\ref{ellret}), the rewrite \eqref{deff}, the interactions inside each hyperplane \eqref{usualtrans}, and the interactions between consecutive hyperplanes \eqref{enerhyp2}--\eqref{defS}. Since $(\ell^1,\dots,\ell^r) \in O(r,\mathbf{N},\mathbf{t})$ satisfies $|S( \ell^1)|+\dots+|S( \ell^r)|=L$ (recall \eqref{equalsitestep}), we have
\begin{equation}
\label{deff2rajap}
\begin{aligned}
Z^3_{L,\alpha,\beta}
&= \eee^{(\alpha+\beta) L} \sum_{r=1}^L \eee^{-\alpha (r-1)} \sum_{ \mathbf{t}\in \cT_{r,L}}\  \sum_{ \mathbf{N}\in \N^r} \
\sum_{ (\ell^1,\dots,\ell^r) \in O(r,\mathbf{N},\mathbf{t})}\\
&\qquad \prod_{j=1}^{r} \bigg[ \frac{1}{\eee^{\beta N_j}}
\bigg(\prod_{i=0}^{N_j} \eee^{-\frac{\beta}{2} |\ell_i^j+\ell_{i+1}^{j}|} \bigg)
\,\eee^{-\frac{\alpha}{2} |S(\tilde\ell^{j-1}) \Delta\,  S(\ell^{j})|}\bigg]
\,\eee^{-\frac{\alpha}{2} |S(\tilde\ell^{r}) \Delta\, S(\ell^{r+1})|}.
\end{aligned}
\end{equation}
To ease computations, we always complete an $r$-tuple $(\ell^1,\dots,\ell^r)\in O(r,\mathbf{N},\mathbf{t})$ with $\ell^0 = \ell^{r+1}= \emptyset$, where $\emptyset$ denotes the empty pattern, with $N_\emptyset=0$, $|\emptyset|=0$ and $S(\emptyset)=\emptyset$. We set $P_\beta(\emptyset)=1$ and, for $t\geq N \in \N$ and $\ell \in \cL_{N,t}$, put
\be{defpbl}
P_\beta(\ell) := \prod_{i=0}^{N} \frac{\eee^{-\frac{\beta}{2} |\ell_i+\ell_{i+1}|}}{c_\beta}
= \bP_\beta\big[ (V_i)_{i=0}^{N+1}=T_N(\ell)\big],
\ee
so that \eqref{deff2rajap} becomes
\begin{equation}
\label{deff2}
\begin{aligned}
\tilde Z^3_{L,\alpha,\beta}
&:= Z^3_{L,\alpha,\beta}\, \frac{c_\beta}{\eee^{2\alpha}} \,
\eee^{-(\alpha+\beta) L}\\
&= \sum_{r=1}^L \sum_{ \mathbf{t}\in \cT_{r,L}}\  \sum_{ \mathbf{N}\in \N^r} \
\sum_{ (\ell^1,\dots,\ell^r) \in O(r,\mathbf{N},\mathbf{t})} \  \prod_{j=1}^{r+1} \frac{c_\beta}{\eee^{\alpha}}\,
\Gamma_\beta^{N_j} P_\beta(\ell^j) \ \eee^{-\frac{\alpha}{2} |S(\tilde\ell^{j-1}) \Delta\, S(\ell^{j})|}\\
&= \sum_{r=1}^L \, \sum_{ (\ell^0,\dots,\ell^{r+1}) \in (\Omega\cup\{\emptyset\})^{r+2}}\,  \ind_{\{|\ell^1|+\dots+|\ell^r|=L\}}\,
\ind_{\{\ell^0=\ell^{r+1}=\emptyset\}}\\
&\qquad\qquad \times \prod_{j=1}^{r+1} \frac{c_\beta}{\eee^{\alpha}}\,
\Gamma_\beta^{N_{\ell^j}} P_\beta(\ell^j) \, \eee^{-\frac{\alpha}{2} |S(\tilde\ell^{j-1}) \Delta\, S( \ell^{j})|}.
\end{aligned}
\end{equation}
The terms $|S(\tilde\ell^{j-1}) \Delta\, S(\ell^{j})|$, $1 \leq j \leq r+1$, represent the interaction between the successive hyperplanes and are  the hardest objects to control.

Below we abbreviate 
\be{wdefs}
w(\ell):=\Gamma_\beta^{N_\ell}P_\beta(\ell), \quad \ell\in\Omega, \qquad w(\emptyset):=1.
\ee 
Note that $w(\tilde\ell)=w(\ell)$ and $H(\tilde\ell)=H(\ell)$, because $\tilde\ell$ has the same pairs of consecutive stretches as $\ell$, up to order and sign. By \eqref{usualtrans} and \eqref{partfunplan3},
\be{wident}
c_\beta\, w(\ell) = \eee^{-\beta(|\ell|-H(\ell))} \leq \eee^{-\beta N_\ell}, \qquad
\sum_{\ell\in\Omega_t} c_\beta\, w(\ell) = \tilde Z^2_{t,\beta}, \qquad t\in\N.
\ee
The right-hand sides of \eqref{wident} make sense also for $\beta=0$. In all formulas below, $c_\beta$ and $w$ enter only through the products $c_\beta w(\ell)$ and $c_\beta\sqrt{w(\ell)w(\ell')}$ (up to positive constants that play no role, such as the scaling of the diagonal matrix $D$ in \eqref{balanced}), and for $\beta=0$ they are to be read via \eqref{wident}, i.e., with $c_0w(\ell):=1$.

\begin{definition}{\bf [Three-dimensional free energy]}
The free energy of the three-dimensional IPDSAW is defined as
\be{fabdef}
f(\alpha,\beta) := \lim_{L\to\infty} \frac{1}{L} \log Z^3_{L,\alpha,\beta}.
\ee
The excess free energy is defined as
\be{}
\tilde f(\alpha,\beta) := f(\alpha,\beta)-(\alpha+\beta) = \lim_{L\to\infty} \frac{1}{L} \log \tilde Z^3_{L,\alpha,\beta}.
\ee
\end{definition}

\begin{remark}{\bf [Observations]}
{\rm (1) In \eqref{fabdef} convergence is guaranteed by superadditivity of the sequence $(\log Z^3_{L,\alpha,\beta}-\alpha)_{L\geq 1}$. This is a consequence of the fact that, for any $L_1,L_2\in \N$, the concatenation of two paths in, respectively, $\cW_{L_1}$ and $\cW_{L_2}$, the second one reflected if necessary, gives a path in $\cW_{L_1+L_2}$, so that $Z^3_{L_1+L_2,\alpha,\beta}\geq\eee^{-\alpha}Z^3_{L_1,\alpha,\beta}Z^3_{L_2,\alpha,\beta}$.\\[0.2cm] 
(2) We see from \eqref{deff2rajap} that $(\alpha,\beta) \mapsto Z^3_{L,\alpha,\beta}\,\eee^{-(\alpha+\beta)L}$ is non-increasing in both $\alpha$ and $\beta$ and is log-convex, being a sum of exponentials of non-positive linear functions of $(\alpha,\beta)$. Consequently, $(\alpha,\beta) \mapsto \tilde f(\alpha,\beta)$ is non-increasing and convex. (The prefactor $c_\beta\eee^{-2\alpha}$ in \eqref{deff2} plays no role in the limit.) Moreover, for every $\bs{\ell}=(\ell^1,\dots,\ell^r)\in\cW_L$ we have $0\leq\sum_{j=1}^r H(\ell^j)\leq\sum_{j=1}^r|\ell^j|=L$ and $0\leq\sum_{j=1}^{r-1}H(\ell^j,\ell^{j+1})\leq\sum_{j=2}^{r}|S(\ell^j)|\leq L$. Hence the partial derivatives of $(\alpha,\beta)\mapsto\frac1L\log Z^3_{L,\alpha,\beta}$ lie in $[0,1]$, so that $(\alpha,\beta)\mapsto f(\alpha,\beta)$ is Lipschitz, and $(\alpha,\beta)\mapsto\tilde f(\alpha,\beta)$ is Lipschitz continuous on $\cQ$, \emph{including its boundary}.\\[0.2cm]
(3) Note that $\tilde f(\alpha,\beta)\geq0$. To see why, let $N\in2\N$ and consider the pattern $\ell^{(N)}:=(N,-N,N,\dots,-N)\in\cL_{N,N(N+1)}$, whose sites fill an $N\times(N+1)$ rectangle. Clearly, $\tilde\ell^{(N)}=\ell^{(N)}$, $H(\ell^{(N)})=N(N-1)$ and $H(\ell^{(N)},\ell^{(N)})=N(N+1)-1$. The path that follows $\ell^{(N)}$ in $N$ consecutive hyperplanes has length $L=N^2(N+1)$ and energy
\be{cubeenergy}
\beta N^2(N-1)+\alpha(N-1)\big(N(N+1)-1\big) \geq (\alpha+\beta)L-(\alpha+2\beta)N^2-2\alpha N,
\ee
so that $\log Z^3_{L,\alpha,\beta}\geq(\alpha+\beta)L-O(L^{2/3})$ along this subsequence, and hence $f(\alpha,\beta)\geq\alpha+\beta$.}\hfill$\spadesuit$
\end{remark}

\begin{definition}{\bf [Three-dimensional phase transition]}
\label{phase transition three}
The parameter space $\cQ:=[0,\infty)^2$ can be partitioned into an extended phase $\cE$ and a collapsed phase $\cC$, defined as
\begin{align}
\label{phasedef}
\nonumber
\mathcal{E} &:= \{(\alpha,\beta)\in \mathcal{Q}\colon\, \tilde f(\alpha,\beta)>0\}, \\
\cC &:= \{(\alpha,\beta)\in \cQ\colon\, \tilde f(\alpha,\beta)=0\}.
\end{align}
Since $(\alpha,\beta) \mapsto \tilde f(\alpha,\beta)$ is convex and non-negative, the set $\cC=\{\tilde f\leq0\} \subset \cQ$ is convex.
\end{definition}

As will become clear below, we need to split $\mathcal{E}$ into two subphases:

\begin{definition}{\bf [Three-dimensional subphase transition]}
\label{sub phase transition}
The extended phase $\cE$ can be partitioned into two subphases, defined as
\begin{align}
\label{subphasedef}
\nonumber
\mathcal{E}_1 &:= \{(\alpha,\beta) \in \mathcal{E}\colon\, \alpha > 2\tilde f(\beta)\}, \\
\mathcal{E}_2 &:=\{(\alpha,\beta) \in \mathcal{E}\colon\,  \alpha \leq 2\tilde f(\beta)\},
\end{align}
where $\tilde f(\beta)$ is the excess free energy of the two-dimensional IPDSAW defined in \eqref{fetwo}.
\end{definition}


\paragraph{Underlying Markovian structure.}

The expression for $\tilde Z^3_{L,\alpha,\beta}$ in \eqref{deff2} leads us to introducing a Markov chain on $\Omega$ that not only simplifies the expression for the partition function, but also allows us to derive a variational formula for the free energy. Define the $\Omega\times \Omega$ matrix $T_{\alpha,\beta}$ as
\begin{align}
\label{transmat}
T_{\alpha,\beta}(\ell, \ell')
&:=  \frac{c_\beta}{\eee^{\alpha}}\, \Gamma_\beta^{N_{\ell'}}\, P_\beta(\ell')\, \eee^{-\frac{\alpha}{2}
|S(\tilde\ell) \Delta\,S(\ell')|}, \quad \ell,\ell' \in \Omega.
\end{align}
By \eqref{wident},
\be{Texpl}
T_{\alpha,\beta}(\ell, \ell') = \eee^{-\alpha}\,\eee^{-\beta(|\ell'|-H(\ell'))}\,\eee^{-\frac{\alpha}{2}|S(\tilde\ell) \Delta\,S(\ell')|},
\ee
and, in accordance with \eqref{deff2},
\be{}
T_{\alpha,\beta}(\emptyset,\ell'):=\frac{c_\beta}{\eee^{\alpha}}\,w(\ell')\,\eee^{-\frac{\alpha}{2}|S(\ell')|},\qquad T_{\alpha,\beta}(\ell,\emptyset):=\frac{c_\beta}{\eee^{\alpha}}\,\eee^{-\frac{\alpha}{2}|S(\ell)|}.
\ee
By \eqref{revrel} and since $w(\tilde\ell)=w(\ell)$, the matrix $T_{\alpha,\beta}$ satisfies the reversibility relation
\be{Trev}
w(\ell)\,T_{\alpha,\beta}(\ell,\ell') = w(\tilde\ell')\,T_{\alpha,\beta}(\tilde\ell',\tilde\ell), \qquad \ell,\ell'\in\Omega.
\ee
Define
\begin{equation}
\label{transmat2}
\begin{aligned}
G_{\alpha,\beta}(\ell)
&:= \sum_{\ell' \in \Omega} T_{\alpha,\beta}(\ell, \ell')= \frac{c_\beta}{\eee^{\alpha}}\,
\sum_{N' \in \N} \sum_{\ell'\in {\mathcal R}_{N'}}  \Gamma_\beta^{N'} P_\beta(\ell')\,
\eee^{-\frac{\alpha}{2} |S(\tilde\ell) \Delta\,  S( \ell')|}\\
&= \frac{c_\beta}{\eee^{\alpha}}\,  \sum_{N' \in \N} \sum_{t\geq N'} \Gamma_\beta^{N'}
\sum_{\ell'\in \cL_{N',t}} P_\beta(\ell')\,  \eee^{-\frac{\alpha}{2} |S(\tilde\ell) \Delta\,  S( \ell')|},
\quad \ell\in \Omega,
\end{aligned}
\end{equation}
where we use the notation
\begin{equation}
\label{defR}
\cR_{N'} :=\{\ell\in \Omega\colon N_\ell=N'\}.
\end{equation}

The following lemma shows that $G_{\alpha,\beta}$ is finite when $\alpha>2\tilde f(\beta)$, i.e., on $\cE_1$.

\begin{lemma}{\bf [Normalisability]}
\label{le:tsuv}
For every $(\alpha,\beta) \in \cQ$ with $\alpha>2\tilde f(\beta)$,
\begin{equation}
G_{\alpha,\beta}(\ell) < \infty \qquad \forall\, \ell\in \Omega.
\end{equation}
\end{lemma}

\bpr
Use \eqref{transmat2} and the inequality $|S(\tilde\ell) \Delta\,  S( \ell')|\geq |S(\ell')|-|S( \tilde\ell)| = |S(\ell')|-|S( \ell)|$, $\ell,\ell'\in \Omega$, to estimate
\begin{equation}
\label{finiteGab}
\begin{aligned}
G_{\alpha,\beta}(\ell)
&\leq \eee^{\frac{\alpha}{2} |S(\ell)|} \sum_{\ell' \in \Omega} \frac{c_\beta}{\eee^{\alpha}}\,
\Gamma_\beta^{N_{\ell'}}\, P_\beta(\ell')\,  \eee^{-\frac{\alpha}{2} |S(\ell')|}\\
&= \frac{c_\beta}{\eee^{\alpha}}\, \eee^{\frac{\alpha}{2} |S(\ell)|} \ \sum_{t \in \N}
\sum _{N=1}^t \Gamma_\beta ^N \sum_{\ell' \in \cL_{N,t}} P_\beta(\ell')\,  \eee^{-\frac{\alpha}{2} t}\\
&= \frac{c_\beta}{\eee^{\alpha}}\, \eee^{\frac{\alpha}{2} |S(\ell)|} \
\sum_{t \in \N} \sum _{N=1}^t \big[\Gamma_\beta \eee^{-\frac{\alpha}{2}}\big]^{\,N}
\sum_{\ell' \in \cL_{N,t}}    P_\beta(\ell')\,  \eee^{-\frac{\alpha}{2} (t-N) }\\
&= \frac{c_\beta}{\eee^{\alpha}}\, \eee^{\frac{\alpha}{2} |S(\ell)|} \
\sum _{N \in \N} \big[\Gamma_\beta \eee^{-\frac{\alpha}{2}}\big]^{\,N} \
\bE_\beta\big ( \eee^{-\frac{\alpha}{2} G_N(V)} \ind_{\{V_{N+1}=0\}}\big).
\end{aligned}
\end{equation}
Clearly, the sum in the right-hand side is finite when $\log \Gamma_\beta-\frac{\alpha}{2}+h_\beta(\frac{\alpha}{2}) < 0$, i.e., when $\alpha >2 \tilde f(\beta)$ (recall \eqref{solgranca}).
\epr

\begin{remark}{\bf [Non-normalisability]}
\label{remmrn}
{\rm Note that $G_{\alpha,\beta}$ is infinite in the interior of $\mathcal{E}_2$. This is an immediate consequence of the inequality $|S(\tilde\ell) \Delta\, S( \ell')| \leq  |S(\ell')|+|S(\ell)|$, $\ell,\ell' \in \Omega$. Indeed, mimicking the computation in \eqref{finiteGab}, we obtain
\begin{equation}
\label{alpbe}
G_{\alpha,\beta}(\ell) \geq \frac{c_\beta}{\eee^{\alpha}}\, \eee^{-\frac{\alpha}{2} |S(\ell)|} \
\sum _{N \in \N} \big[\Gamma_\beta \eee^{-\frac{\alpha}{2}}\big]^{\,N} \
\bE_\beta\big ( \eee^{-\frac{\alpha}{2} G_N(V)}  \ind_{\{V_{N+1}=0\}}\big).
\end{equation}
The sum in the right-hand side is infinite when $\log \Gamma_\beta-\frac{\alpha}{2}+h_\beta(\frac{\alpha}{2})>0$, i.e., when $\alpha < 2 \tilde f(\beta)$.}\hfill$\spadesuit$
\end{remark}

\begin{remark}{\bf [Collapsed phase]}
\label{remCC}
{\rm We expect that $\cC\subset\{\alpha>2\tilde f(\beta)\}$, i.e., that the dotted curve in Fig.~\ref{Fig:phase-diag} lies in $\cE$, so that $G_{\alpha,\beta}<\infty$ on all of $\cE_1\cup\cC$. We can only prove the weaker statement $\{\alpha<\tilde f(\beta)\}\subset\cE$ (see Theorem~\ref{bounds}(b) below). The Markov chain with transition matrix $K_{\alpha,\beta}$ below serves as a guide. The proofs of Theorems~\ref{varforexcess}--\ref{bounds} do not rely on it.}\hfill$\spadesuit$
\end{remark}

At this stage, for $(\alpha,\beta)\in\cQ$ with $\alpha>2\tilde f(\beta)$ we may introduce the transition matrix
\be{transmat3}
K_{\alpha,\beta}(\ell, \ell') := \frac{T_{\alpha,\beta}(\ell, \ell')}{G_{\alpha,\beta}(\ell)},
\quad \ell,\ell'\in \Omega.
\ee
We can rewrite the partition function in \eqref{deff2} with the help of the Markov chain $(\ell^j)_{j\geq 0}$ on $\Omega$  starting from $\emptyset$ with transition matrix defined in \eqref{transmat3}. Denoting by $P_{K_{\alpha,\beta}}$ the law of this Markov chain, we have
\begin{equation}
\label{deff3}
\begin{aligned}
\tilde Z^3_{L,\alpha,\beta}
&= \sum_{r=1}^L  E_{K_{\alpha,\beta}}\left[\prod_{j=0}^{r} G_{\alpha,\beta}(\ell^j)\,
\ind_{\{|\ell^1|+\dots+|\ell^r|=L\}} \ind_{\{\ell^{r+1}=\emptyset\}}\right],
\end{aligned}
\end{equation}
where we count the $r+1$ transitions between successive hyperplanes. Introduce the pair empirical measure $\mathfrak{L}_{r+1}(\ell^1,\dots,\ell^r)$
\be{pairemp}
\mathfrak{L}_{r+1} = \frac{1}{r+1} \sum_{j=0}^r \delta_{(\ell^j,\ell^{j+1})},
\ee
which is an element of
\be{pairspace}
\tilde{\mathcal{P}}(\Omega\times \Omega) = \text{the set of probability measures on $\Omega\times \Omega$
with the same marginals.}
\ee
Then
\be{utipairemp}
\tilde Z^3_{L,\alpha,\beta}
= \sum_{r=1}^L  E_{K_{\alpha,\beta}}\Big[ \eee^{(r+1)
\sum_{\ell,\ell'} \mathfrak{L}_{r+1}(\ell,\ell') \log G_{\alpha,\beta}(\ell)}
\ind_{\big\{\sum_{\ell,\ell'} \mathfrak L_{r+1}(\ell,\ell') |\ell | \,
=\, \frac{L}{r+1}\big\}} \ind_{\big\{\ell^{r+1}=\emptyset\big\}}\Big],
\ee
where we use that $\ell^0 = \ell^{r+1} = \emptyset$.

\begin{remark}{\bf [Convention]}
{\rm In \eqref{deff3}--\eqref{utipairemp}, the state space is $\Omega\cup\{\emptyset\}$, and the normalisation in \eqref{transmat3} must include the transition to $\emptyset$, i.e., $G_{\alpha,\beta}(\ell)$ must be replaced by $G_{\alpha,\beta}(\ell)+T_{\alpha,\beta}(\ell,\emptyset)$. Since these formulas only serve as motivation, we do not burden the notation with this replacement.}\hfill$\spadesuit$
\end{remark}

\begin{remark}{\bf [Comparison]}
{\rm Recall \eqref{deffamtraj}, \eqref{deff} and \eqref{partfunplan}, and observe that, for $\alpha \geq 0$,
\be{echalpbe}
Z^3_{L,\alpha,0} \geq Z^2_{L,\alpha}, \qquad L\in \N.
\ee
This is a consequence of the fact that every PDSAW trajectory contributing to $Z^2_{L,\alpha}$ (i.e., $\ell \in \Omega_L$) can be seen as a trajectory contributing to $Z^3_{L,\alpha,0}$, with the same energy and after changing its preferential direction from $e_2$ to $e_1$. Indeed, after such a rotation, for $N\leq L$ a trajectory $\ell = (\ell_1,\dots,\ell_N) \in \cL_{N,L}$ becomes a trajectory in $O(N,1_N,(|\ell_1|+1,\dots,|\ell_N|+1)) \subset \cW_{L}$, with $1_N$ the vector in $\N^N$ whose coordinates are all $1$. Hence $\tilde f(\alpha,0)=f(\alpha,0)-\alpha\geq f(\alpha)-\alpha=\tilde f(\alpha)$, where the right-hand side is the two-dimensional excess free energy at parameter $\alpha$. It follows that $\tilde{f}(\alpha,0) > 0$ for all $\alpha < \beta_c^*$, with $\beta_c^*$ the critical threshold for the two-dimensional IPDSAW.}\hfill$\spadesuit$
\end{remark}


\section{Main theorems}
\label{sec:main}

\noindent
For $\alpha>2\tilde f(\beta)$, the sequence of patterns $(\ell^{j})_{j\in \N}$ forms a Markov chain on $\Omega$ with initial distribution $\delta_{\emptyset}$ and transition matrix $K_{\alpha,\beta}$. The representation in \eqref{utipairemp} suggests to compute the free energy via the large deviation principle (LDP) for the sequence of pair empirical measures, whose rate function is \cite[Chapter 4]{FdH2000}
\begin{equation}
\label{rate-function}
I_{\alpha,\beta}(\nu) := \sum_{\ell,\ell'\in \Omega} \, \nu(\ell,\ell') \,
\log\bigg[\frac{\nu(\ell,\ell')}{\bar\nu(\ell)\, K_{\alpha,\beta}(\ell,\ell')} \bigg],
\quad \nu\in \tilde{\mathcal{P}}(\Omega\times \Omega),
\end{equation}
where $\bar \nu$ is the left-marginal of $\nu$. However, the tail condition on $K_{\alpha,\beta}$ that guarantees a proper LDP is problematic in the present setting, and the normalisation $G_{\alpha,\beta}$ is infinite in $\cE_2$. We therefore work directly with the matrix $T_{\alpha,\beta}$, which needs no normalisation. 

For finitely supported $\nu\in\tilde{\mathcal P}(\Omega\times\Omega)$, define
\be{Lnu}
\cL_{\alpha,\beta}(\nu):=\sum_{\ell,\ell'\in \Omega} \nu(\ell,\ell')\,
\big[ \log T_{\alpha,\beta}(\ell,\ell') - \log  \nu(\ell,\ell')+\log \bar \nu(\ell) \big].
\ee
This sum equals $\sum_{\ell\in\Omega}\bar\nu(\ell)\log G_{\alpha,\beta}(\ell)-I_{\alpha,\beta}(\nu)$ whenever $G_{\alpha,\beta}<\infty$, but it also makes sense without the normalisation.

\medskip\noindent
{\bf I.}
Our first theorem gives a variational formula for the excess free energy, and will be proved in Section~\ref{sec:LDP}.

\begin{theorem}{\bf [Variational formula for excess free energy]}
\label{varforexcess}
For $\kappa\in(0,1]$, let
\begin{equation}
\label{Skvarfor}
S_{\alpha,\beta}(\kappa) := \sup\bigg\{\cL_{\alpha,\beta}(\nu)\colon\,\nu\in \tilde{\mathcal{P}}(\Omega\times \Omega)
\text{ finitely supported},\,\sum_{\ell\in \Omega} \bar\nu(\ell) |\ell |=\frac{1}{\kappa}\bigg\}
\end{equation}
and put
\begin{equation}
\label{varfor}
s(\alpha,\beta):=\max\left\{0,\sup_{\kappa\in(0,1]}\kappa S_{\alpha,\beta}(\kappa)\right\}.
\end{equation}
Then, for every $(\alpha,\beta)\in\cQ$,
\begin{equation}
\label{varforineq}
s(\alpha,\beta)\ \leq\ \tilde f(\alpha,\beta)\ \leq\ \max\big\{s(\alpha,\beta),\tilde f(\beta)\big\},
\end{equation}
with $\tilde f(\beta)$ the two-dimensional excess free energy defined in \eqref{fetwo}. In particular, if $s(\alpha,\beta)\geq\tilde f(\beta)$, then
\begin{equation}
\label{varforeq}
\tilde f(\alpha,\beta) = s(\alpha,\beta).
\end{equation}
The latter condition holds for all $(\alpha,\beta)$ with $\beta\geq\beta_c^*$ (for which $\tilde f(\beta)=0$), and also for all $(\alpha,\beta)$ with $\tilde f(\alpha,\beta)>\tilde f(\beta)$.
\end{theorem}

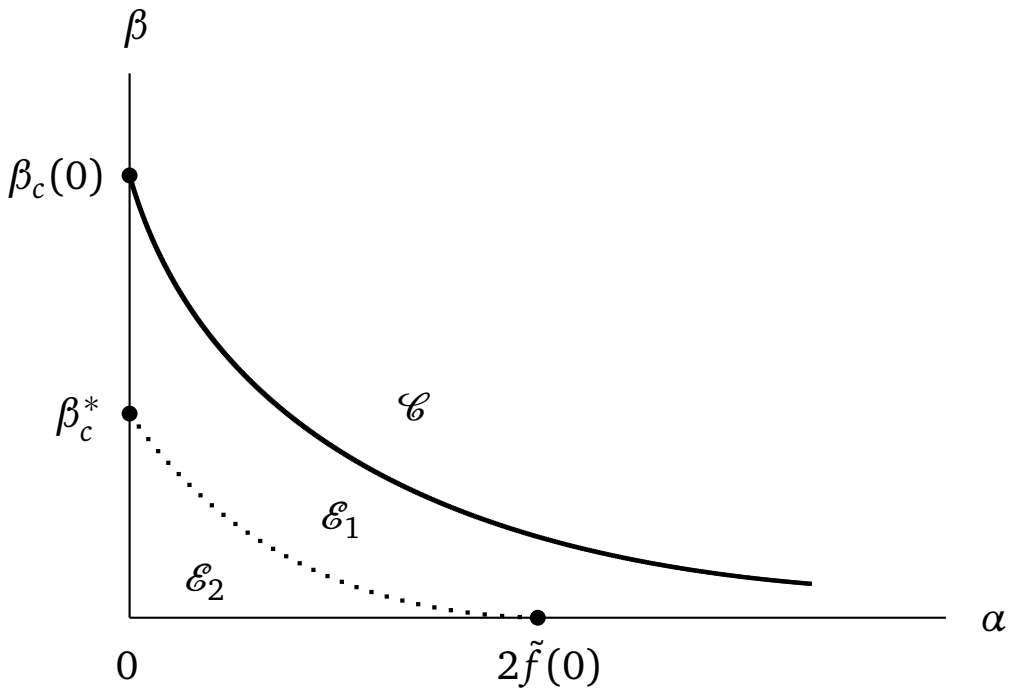
\begin{figure}[htbp]
\vspace{-1cm}
\begin{center}
\setlength{\unitlength}{0.45cm}
\begin{picture}(12,12)(0,-0.3)
\put(0,0){\line(6,0){12}}
\put(0,0){\line(0,7){8}}
\thicklines\qbezier(0,6.5)(1.5,1.2)(10,0.5)
\qbezier[30](0,3)(2,0.1)(6,0)
\put(-.2,-.9){$0$}
\put(12.5,-0.2){$\alpha$}
\put(-0.1,8.5){$\beta$}
\put(-1.1,2.8){$\beta_c^*$}
\put(-1.8,6.3){$\beta_c(0)$}
\put(5.4,-0.9){$2 \tilde f(0)$}
\put(6,0){\circle*{.2}}
\put(0,6.5){\circle*{.2}}
\put(0,3){\circle*{.2}}
\put(0.8,0.4){$\cE_2$}
\put(2.8,1.3){$\cE_1$}
\put(3.9,2.9){$\cC$}
\end{picture}
\vspace{0.3cm}
\end{center}
\caption{Picture of the phase diagram for the three-dimensional IPDSAW (recall \eqref{phasedef}). The collapsed phase $\cC$ and the extended phase $\cE = \cE_1 \cup \cE_2$ are separated by the phase transition curve $\alpha\mapsto \beta_c(\alpha)$ (which itself lies in $\cC$). The extended phase has two subphases: $\cE_1$ above the dotted curve and $\cE_2$ below and on the dotted curve (recall \eqref{subphasedef}). In $\cE_1$ (and, subject to Remark~\ref{remCC}, in $\cC$) the Markovian representation of the polymer chain applies, while in $\cE_2$ it does not (see Remark \ref{remmrn}). The dotted curve $\{(2 \tilde f(\beta),\beta)\colon\,\beta\in [0,\beta_c^*]\}$ (which belongs to $\cE_2$ wherever it lies in $\cE$) is defined in terms of the two-dimensional IPDSAW, and is expected to lie strictly below the phase transition curve (see Remark~\ref{remCC} and Fig.~\ref{Fig:regions} below).}
\label{Fig:phase-diag}
\end{figure}

\medskip\noindent
{\bf II.}
Our second theorem identifies the phase diagram (see Fig.~\ref{Fig:phase-diag}), and will be proved in Section~\ref{sec:propphd}.

\begin{theorem}{\bf [Phase diagram]}
\label{critcurv}
There exists a critical curve $\beta_c\colon\,[0,\infty)\to [0,\infty)$, separating $\cC$ and $\cE$, such that
\begin{equation}
\begin{aligned}
\mathcal{E} &= \big\{(\alpha,\beta)\in \mathcal{Q}\colon\, \beta<\beta_c(\alpha)\big\},\\
\cC &= \big\{(\alpha,\beta)\in \cQ\colon\, \beta\geq\beta_c(\alpha)\big\}.
\end{aligned}
\end{equation}
The following properties hold:
\begin{enumerate}
\item[(1)]
$\beta_c(\alpha) := \inf\{\beta \geq 0\colon\, \tilde f(\alpha,\beta)=0\}$.
\item[(2)]
$\beta_c(\alpha)>0$ for $\alpha\in [0,\infty)$ and $\lim_{\alpha\to \infty} \beta_c(\alpha)=0$.
\item[(3)]
$\alpha \mapsto \beta_c(\alpha)$ is continuous, non-increasing and convex on $[0,\infty)$.
\item[(4)]
$\beta_c(0) \in (0,\infty)$ is the unique solution of the equation
\be{defbc0}
c_\beta \sum_{N \in \N} \Gamma_\beta^N \bP_\beta(V_{N+1}=0)=1.
\ee
Moreover, $\beta_c(0)>\beta_c^*$, where $\beta_c^* \in (0,\infty)$ is the critical threshold of the two-dimensional IPDSAW (which is the unique solution of the equation $\Gamma_\beta=1$). Numerically, $\beta_c^*=2\log y_*\approx 1.2188$ with $y_*$ the real root of $y^3=y^2+y+1$, and $\beta_c(0)\approx 1.4047$.
\end{enumerate}
\end{theorem}

\medskip\noindent
{\bf III.}
Our third theorem makes Parts (2)--(3) of Theorem~\ref{critcurv} quantitative, and will be proved in Section~\ref{sec:proofbounds}. For $\alpha\in(0,\infty)$, put $\sigma_\alpha:=\coth(\alpha/4)$ and $\tau_\alpha:=\eee^{-\alpha/2}\sigma_\alpha$ (note that $\tau_\alpha<\sigma_\alpha$). Define
\be{defPsi}
\Psi(\alpha,\beta):=\eee^{-\alpha}\,\bigg[\frac{\eee^{-\beta}\sigma_\alpha}{1-\eee^{-\beta}\sigma_\alpha}
+\frac{\eee^{-\beta}\tau_\alpha}{1-\eee^{-\beta}\tau_\alpha}\bigg]
\quad\text{if } \eee^{-\beta}\sigma_\alpha<1, \qquad \Psi(\alpha,\beta):=\infty \quad\text{otherwise}.
\ee

\begin{theorem}{\bf [Bounds on the critical curve]}
\label{bounds}
\begin{enumerate}
\item[(a)]
If $\Psi(\alpha,\beta)\leq1$, then $(\alpha,\beta)\in\cC$. Consequently, $\beta_c(\alpha)\leq U(\alpha)$ with $U(\alpha):=\inf\{\beta>0\colon\,\Psi(\alpha,\beta)\leq1\}$, and $U(\alpha)=(2+o(1))\,\eee^{-\alpha/2}$ as $\alpha\to\infty$.
\item[(b)]
If $\Phi_\beta(\alpha)>\eee^{\alpha}$ (recall \eqref{defPhi}), in particular, if $\alpha<\tilde f(\beta)$, then $(\alpha,\beta)\in\cE$. For $\alpha=0$ this condition is the same as \eqref{defbc0}.
\item[(c)]
If $\log(1+\eee^{-2\alpha-\beta})>2\beta$, then $(\alpha,\beta)\in\cE$. Consequently, $\beta_c(\alpha)\geq(\frac12+o(1))\,\eee^{-2\alpha}$ as $\alpha\to\infty$.
\end{enumerate}
\end{theorem}

\medskip\noindent
{\bf IV.}
To say more about the phase diagram we need to make a compactness assumption throughout the phase $\mathcal{E}_1 \cup \cC$. 

\begin{definition}{\bf [Key matrices]}
\begin{itemize}
\item[(1)] 
For $(\alpha,\beta,C) \in \cQ \times \R$, let $\mathfrak{M}_{\alpha,\beta,C}$ be the matrix defined by
\begin{equation}
\label{Mfrakdef}
\mathfrak{M}_{\alpha,\beta,C}(\ell,\ell') := T_{\alpha,\beta}(\ell,\ell')\,\eee^{-C |\ell |}, \quad \ell,\ell' \in \Omega,
\end{equation}
where $T_{\alpha,\beta}$ is the matrix introduced in \eqref{transmat}.
\item[(2)]
Let
\be{Mstar}
\mathfrak{M}^*_{\alpha,\beta,C}(\ell,\ell') := \frac{c_\beta}{\eee^{\alpha}}\,
\sqrt{w(\ell)\, \eee^{-C|\ell|}}\,\eee^{-\frac{\alpha}{2} |S(\tilde\ell) \Delta\,S(\ell')|}\, \sqrt{w(\ell')\, \eee^{-C|\ell'|}},
\qquad \ell,\ell'\in\Omega,
\ee
be the balanced version of $\mathfrak{M}_{\alpha,\beta,C}$, i.e., 
\be{balanced}
\mathfrak M^*_{\alpha,\beta,C} = D\,\mathfrak M_{\alpha,\beta,C}\,D^{-1}
\ee 
with $D$ the diagonal matrix with entries $D(\ell,\ell) = \sqrt{w(\ell)\,\eee^{C|\ell|}}$. 
\item[(3)]
Let $J$ be the permutation matrix of the involution $\ell\mapsto\tilde\ell$, i.e., $(Jf)(\ell)=f(\tilde\ell)$, which is unitary on $\ell^2(\Omega)$. Let
\be{Msharp}
\mathfrak{M}^\sharp_{\alpha,\beta,C}(\ell,\ell') = \frac{c_\beta}{\eee^{\alpha}}\,
\sqrt{w(\ell)\, \eee^{-C|\ell|}}\,\eee^{-\frac{\alpha}{2} |S(\ell) \Delta\,S(\ell')|}\, \sqrt{w(\ell')\, \eee^{-C|\ell'|}},
\ee
be the symmetrised version of $\mathfrak{M}^*_{\alpha,\beta,C}$ (recall \eqref{revrel}) with $\mathfrak{M}^\sharp_{\alpha,\beta,C}:=J\,\mathfrak{M}^*_{\alpha,\beta,C}$ and $(\mathfrak M^*_{\alpha,\beta,C})^T=J\,\mathfrak M^*_{\alpha,\beta,C}\,J$. Note that $\mathfrak{M}^\sharp_{\alpha,\beta,C}$ is positive semi-definite (because $|S(\ell)\Delta S(\ell')|=\|1_{S(\ell)}-1_{S(\ell')}\|^2_{\ell^2(\Z^2)}$, so that $(\ell,\ell')\mapsto\eee^{-\frac{\alpha}{2}|S(\ell)\Delta S(\ell')|}$ is a Gaussian kernel, which is positive definite \cite[Chapter 3]{BCR84}). Since $J$ is unitary, $\mathfrak M^*_{\alpha,\beta,C}$ and $\mathfrak M^\sharp_{\alpha,\beta,C}$ have the same operator norm and the same Hilbert-Schmidt norm. 
\item[(4)]
Let $\rho_{\alpha,\beta}(C)$ be the convergence parameter of $\mathfrak{M}_{\alpha,\beta,C}$ in the sense of Vere-Jones \cite[Chapter 6]{Seneta81}, i.e.,
\begin{equation}
\label{RR}
\rho_{\alpha,\beta}(C) := \lim_{n\to\infty} \big[\mathfrak{M}^n_{\alpha,\beta,C}(\ell,\ell)\big]^{1/n}\in(0,\infty].
\end{equation}
This limit exists by supermultiplicativity, and does not depend on $\ell\in\Omega$ because all entries of $\mathfrak M_{\alpha,\beta,C}$ are strictly positive. Since $(\mathfrak M^*_{\alpha,\beta,C})^n(\ell,\ell)=\mathfrak M^n_{\alpha,\beta,C}(\ell,\ell)$, $\rho_{\alpha,\beta}(C)$ is also the convergence parameter of $\mathfrak M^*_{\alpha,\beta,C}$. By Lemma~\ref{lem:spectral} below, $\rho_{\alpha,\beta}(C)$ coincides with the spectral radius of $\mathfrak{M}^*_{\alpha,\beta,C}$ on $\ell^2(\Omega)$ whenever $\mathfrak{M}^*_{\alpha,\beta,C}$ is bounded. Since $\mathfrak M_{\alpha,\beta,C+h}\leq\eee^{-h}\mathfrak M_{\alpha,\beta,C}$ entrywise, $\rho_{\alpha,\beta}(C+h)\leq \eee^{-h}\rho_{\alpha,\beta}(C)$ for $h>0$. In particular, $C \mapsto \rho_{\alpha,\beta}(C)$ is strictly decreasing whenever it is finite.
\end{itemize}
\end{definition}

\noindent
The following assumption allows us to move forward.

\begin{assumption}{\bf [Compactness]}
\label{compactness}
The operator $\mathfrak{M}^*_{\alpha,\beta,C}$ is bounded on $\ell^2(\Omega)$, and $\rho_{\alpha,\beta}(C)$ is its unique principal eigenvalue (i.e., a simple isolated eigenvalue with strictly positive eigenvector equal to its spectral radius), in the following parameter ranges:\\
(a) For every $(\alpha,\beta) \in \cC$ and  $C \in [0,\infty)$.\\
(b) For every $(\alpha,\beta) \in \mathcal{E}_1$ and $C \in R_{\alpha,\beta}$ with $R_{\alpha,\beta} = (\tilde{f}(\alpha,\beta)-\delta_{\alpha,\beta},\infty)$ for some $\delta_{\alpha,\beta}>0$.
\end{assumption}

\noindent
In Section~\ref{sec:subregions} we will identify explicit subregions of $\cQ$ in which this assumption is satisfied.

Our fourth theorem identifies the excess free energy and the critical curve in terms of the convergence parameter, and will be proved in Section~\ref{sec:characpd}.

\begin{theorem}{\bf [Critical curve]}
\label{critcurviden}
\begin{enumerate}
\item[(a)]
For every $(\alpha,\beta)\in\cC$, $\rho_{\alpha,\beta}(0)\leq1$, with strict inequality when $\beta>\beta_c(\alpha)$.
\item[(b)]
Subject to Assumption~\ref{compactness}(b), for every $(\alpha,\beta)\in\cE_1$ the excess free energy $\tilde f(\alpha,\beta)$ equals $s(\alpha,\beta)$ and is the unique solution $C$ of the equation
\be{fidthm}
\rho_{\alpha,\beta}(C) = 1.
\ee
\item[(c)]
Fix $\alpha\in[0,\infty)$, and suppose that there is an $\eta\in(0,\beta_c(\alpha))$ such that, for all $\beta\in[\beta_c(\alpha)-\eta,\beta_c(\alpha))$, $\rho_{\alpha,\beta}(0)<\infty$ and $\tilde f(\alpha,\beta)=s(\alpha,\beta)$ (subject to Assumption~\ref{compactness}(b), this holds when $(\alpha,\beta)\in\cE_1$ and $0\in R_{\alpha,\beta}$ for these $\beta$). Then $\beta_c(\alpha)$ is the unique solution $\beta$ of the equation
\be{critthm}
\rho_{\alpha,\beta}(0) = 1.
\ee
Without any assumption, this conclusion holds whenever $(\alpha,\beta_c(\alpha))\in\cR_1\cup\cR_2$, with $\cR_1,\cR_2$ the regions defined in \eqref{Rdefs} below, in particular for all $\alpha\in[0,\alpha_1)$ (see Theorem~\ref{order}(c) below).
\end{enumerate}
\end{theorem}

\noindent
Note that \eqref{fidthm} cannot hold with $C=\tilde f(\alpha,\beta)=0$ in the interior of $\cC$, because there $\rho_{\alpha,\beta}(0)<1$ by Part (a).

\medskip\noindent
{\bf V.}
Our fifth theorem states that the suprema in \eqref{Skvarfor} and \eqref{varfor} have unique maximisers, and will be proved in Section~\ref{sec:characpd}.

\begin{theorem}{\bf [Maximisers]}
\label{uniqueness-of-nu}
Subject to Assumption~\ref{compactness}:\\
(1) For every $(\alpha,\beta)\in\cE_1$, the supremum in \eqref{Skvarfor}, taken over all $\nu$ with $\sum_\ell\bar\nu(\ell)|\ell|=1/\kappa$, has a unique maximiser $\nu^*_\kappa$ for every $\kappa\in(0,1]$ such that $1/\kappa$ lies in the range of $C\mapsto-\frac{\ddd}{\ddd C}\log\rho_{\alpha,\beta}(C)$ on $R_{\alpha,\beta}$ (which includes $\kappa=\kappa^*_{\alpha,\beta}$).\\
(2) For every $(\alpha,\beta)\in\cE_1$, the supremum over $\kappa$ in \eqref{varfor} has a unique maximiser $\kappa^*_{\alpha,\beta}$.
\end{theorem}

\noindent
In Section~\ref{sec:characpd} we derive expressions for $\nu^*_\kappa$ and $\kappa^*_{\alpha,\beta}$ in terms of the principal eigenvalue $\rho_{\alpha,\beta}(C)$ for an appropriate choice of $C \in R_{\alpha,\beta}$ that depends on $\kappa,\alpha,\beta$ (see \eqref{derC}--\eqref{critrels} below).

\medskip\noindent
{\bf VI.}
Our sixth theorem concerns the order of the phase transition, does not need Assumption~\ref{compactness}, and will be proved in Section~\ref{sec:order}. We say that the phase transition at $(\alpha,\beta_c(\alpha))$ is of \emph{first order} when the left derivative of the convex function $\beta\mapsto\tilde f(\alpha,\beta)$ at $\beta_c(\alpha)$ is strictly negative (while the right derivative is zero), and of \emph{higher order} when it is zero.

\begin{theorem}{\bf [Order of the phase transition]}
\label{order}
\begin{enumerate}
\item[(a)]
For every $(\alpha,\beta)\in\cQ$ and every $C<0$, $\rho_{\alpha,\beta}(C)=\infty$. Consequently, at the critical curve the slope of $C\mapsto\log\rho_{\alpha,\beta_c(\alpha)}(C)$ at $C=0$ is a right derivative, which is either finite or infinite.
\item[(b)]
For $\alpha=0$ the phase transition is of first order, namely,
\be{slope0}
\lim_{\beta\uparrow\beta_c(0)}\frac{\ddd}{\ddd\beta}\tilde f(0,\beta)
=-\frac{\sum_{\ell\in\Omega}\big(|\ell|-H(\ell)\big)\,\eee^{-\beta_c(0)(|\ell|-H(\ell))}}{\sum_{\ell\in\Omega}|\ell|\,\eee^{-\beta_c(0)(|\ell|-H(\ell))}}\in(-1,0),
\ee
where both sums are finite. The denominator equals $1/\kappa^*_{0,\beta_c(0)}$, the mean number of monomers per hyperplane at criticality. Numerically, the right-hand side of \eqref{slope0} is $\approx-0.7245$, and $1/\kappa^*_{0,\beta_c(0)}\approx6.14$.
\item[(c)]
More generally, suppose that $(\alpha,\beta_c(\alpha))\in\cR_1\cup\cR_2$, with $\cR_1,\cR_2$ the regions defined in \eqref{Rdefs} and Lemma~\ref{lem:HS} below. Then $\kappa^*_{\alpha,\beta_c(\alpha)}>0$, $C_\alpha<\infty$ (see \eqref{Calpha} below) and
\be{slopealpha}
\lim_{\beta\uparrow\beta_c(\alpha)}\frac{\tilde f(\alpha,\beta)}{\beta_c(\alpha)-\beta}=C_\alpha\,\kappa^*_{\alpha,\beta_c(\alpha)}\in\big[\kappa^*_{\alpha,\beta_c(\alpha)},1\big],
\ee
so that the phase transition is of first order. Since $\beta_c(0)>\beta_c^*$ and $\alpha\mapsto\beta_c(\alpha)$ is continuous, this conclusion applies to all $\alpha\in[0,\alpha_1)$ for some $\alpha_1>0$. A numerical evaluation based on Theorem~\ref{bounds}(b) gives $\alpha_1\geq0.12$.
\end{enumerate}
\end{theorem}

\noindent
Theorem~\ref{order} does not rely on Assumption~\ref{compactness}. Part (a) is a direct computation, Part (b) uses the renewal structure at $\alpha=0$, and in Part (c) the required spectral properties hold automatically on $\cR_1\cup\cR_2$, because there the operator $\mathfrak M^*_{\alpha,\beta,C}$ is Hilbert-Schmidt for all $C\geq0$ (Lemma~\ref{lem:HS} below). In Part (c), $\kappa^*_{\alpha,\beta_c(\alpha)}$ denotes the inverse of the mean pattern length under the critical marginal (see \eqref{critrels} and Step 3 of the proof).


\section{Discussion}
\label{sec:disc}

\begin{figure}[htbp]
\begin{center}
\includegraphics[width=0.8\linewidth]{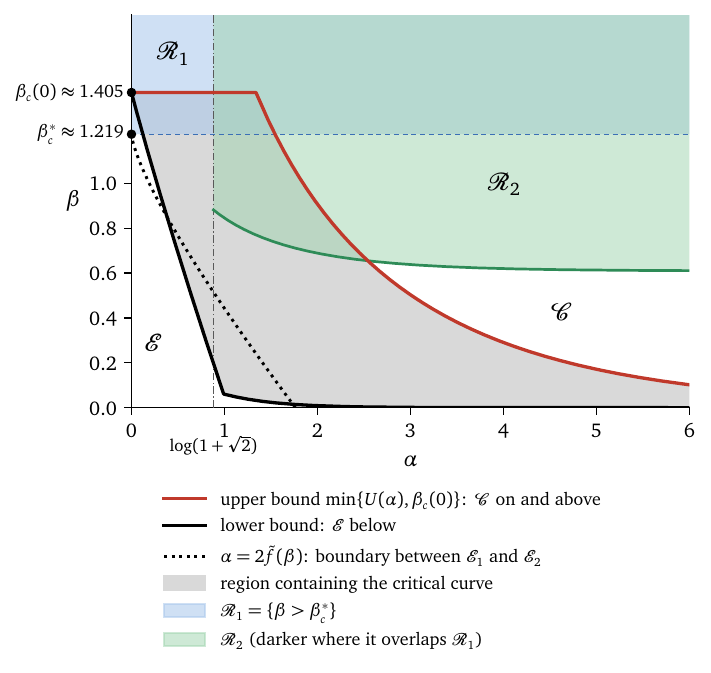}
\end{center}
\caption{Quantitative picture of the phase diagram. \emph{Grey region}: the region to which Theorem~\ref{bounds}, combined with $\beta_c(\alpha)\leq\beta_c(0)$, confines the critical curve. On and above the red curve $\beta=\min\{U(\alpha),\beta_c(0)\}$ lies $\cC$ (Theorem~\ref{bounds}(a) and Theorem~\ref{critcurv}(3)--(4)). Below the black curve lies $\cE$ (Theorem~\ref{bounds}(b),(c)). The black curve is the boundary of the union of the region $\{\Phi_\beta(\alpha)>\eee^{\alpha}\}$ (which ends at $(0,\beta_c(0))$) and the region $\{\log(1+\eee^{-2\alpha-\beta})>2\beta\}$ (which produces the tail for $\alpha\gtrsim1$). \emph{Dotted curve}: the curve $\alpha=2\tilde f(\beta)$ separating $\cE_1$ and $\cE_2$, computed from \eqref{solgranca}, which runs from $(0,\beta_c^*)$ to $(2\tilde f(0),0)=(2\log(1+\sqrt2),0)$ and lies below the black curve for $\beta\geq0.85$. \emph{Blue region}: $\cR_1$. \emph{Green region}: $\cR_2$ (its lower boundary decreases from $\log(1+\sqrt2)\approx0.881$ to $\frac12\beta_c^*\approx0.609$). The vertical dash-dotted line is $\alpha=\log(1+\sqrt2)$. The thresholds $\beta_c(0)$ and $\beta_c^*$ are defined in Theorem~\ref{critcurv}(4), the function $U(\alpha)$ in Theorem~\ref{bounds}(a), and the regions $\cR_1,\cR_2$ in \eqref{Rdefs}. (The random-walk quantities were evaluated numerically, with the state space of the random walk $V$ truncated to $\{-400,\dots,400\}$. Doubling the truncation does not change the curves within plotting accuracy.)}
\label{Fig:regions}
\end{figure}

\noindent
{\bf 1.}
We expect that Assumption~\ref{compactness} holds throughout $\cE_1 \cup \cC$. Unfortunately, we are unable to prove this, because the interaction between successive hyperplanes is delicate. In Section~\ref{sec:subregions} we will identify explicit subregions of $\cQ$ in which the operator $\mathfrak{M}^*_{\alpha,\beta,C}$ acting on $\ell^2(\Omega)$ is Hilbert-Schmidt, i.e., $\sum_{\ell,\ell'\in\Omega} \mathfrak{M}^*_{\alpha,\beta,C}(\ell,\ell')^2 < \infty$. The latter implies that $\rho_{\alpha,\beta}(C)$ is the principal eigenvalue of $\mathfrak{M}^*_{\alpha,\beta,C}$ (see Section~\ref{sec:subregions} and \cite[Appendix A]{DMR2014}), and that $(\alpha,\beta,C) \mapsto \rho_{\alpha,\beta}(C)$ is analytic on the interior of the corresponding parameter range (see \cite[Lemma 1.3]{CR73}). By the implicit function theorem, this in turn implies that $(\alpha,\beta) \mapsto \tilde f(\alpha,\beta)$ is analytic in these subregions, which precludes further phase transitions. The subregions considered in Section~\ref{sec:subregions} are the following (see Fig.~\ref{Fig:regions}):
\be{Rdefs}
\begin{aligned}
\cR_1 &= \big\{(\alpha,\beta) \in \cQ\colon\,\beta > \beta_c^*\big\},\\
\cR_2 &= \big\{(\alpha,\beta) \in \cQ\colon\,\alpha > \log(1+\sqrt{2}),\,\Gamma_{2\beta}\coth(\tfrac{\alpha}{2})<1\big\},\\
\cR_3 &= \big\{(\alpha,\beta) \in \cQ\colon\,\alpha > \log(1+\sqrt{2}),\, 2\tilde{f}(\alpha,\beta) > g_\alpha(2\beta)\big\},
\end{aligned}
\ee
with $g_\alpha$ defined in \eqref{gdef} below. Note that $\log(1+\sqrt{2})=\tilde f(0)$ is the logarithm of the connective constant of the two-dimensional PDSAW. On $\cR_1$ and $\cR_2$ the operator $\mathfrak{M}^*_{\alpha,\beta,C}$ is Hilbert-Schmidt for every $C\in[0,\infty)$, so these regions also contain collapsed points and, possibly, part of the critical curve. On $\cR_3\subset\cE$ it is Hilbert-Schmidt for every $C\in R_{\alpha,\beta}$. The lower boundary of $\cR_2$ decreases from $\log(1+\sqrt{2})\approx0.881$ at $\alpha=\log(1+\sqrt{2})$ to $\frac12\beta_c^*\approx0.609$ as $\alpha\to\infty$. (Incidentally, instead of showing that $\mathfrak{M}^*_{\alpha,\beta,C}$ is Hilbert-Schmidt, it is also enough to show that $\mathfrak{M}_{\alpha,\beta,C}$ is positive recurrent in the sense of Vere-Jones theory. In practice, however, the latter condition is cumbersome to verify.)

\medskip\noindent
{\bf 2.}
Theorem~\ref{varforexcess} characterises the excess free energy in terms of a variational formula (on the region where $s(\alpha,\beta)\geq\tilde f(\beta)$, with two-sided bounds elsewhere). Theorem~\ref{critcurv} identifies the key properties of the phase transition curve. Part (1) says that the phase transition curve itself lies in $\cC$. Part (2) says that no matter how large the \emph{inter-hyperplane} interaction $\alpha$ is, for small enough \emph{intra-hyperplane} interaction $\beta$ the polymer is in the extended phase. In other words, collapse of the polymer does not occur when $\beta=0$, irrespective of $\alpha$. On the other hand, collapse does occur when $\alpha=0$ and $\beta$ is large enough. Part (3) says that the two interactions reinforce each other: the larger one interaction is, the smaller the other interaction needs to be to induce the collapse.  Part (4) shows that for $\alpha=0$ a larger value of $\beta$ is needed in the three-dimensional IPDSAW to induce collapse than in the two-dimensional IPDSAW. The reason is that the three-dimensional IPDSAW has more entropy. The formula in \eqref{defbc0} identifying the critical threshold is given in terms of the two quantities $c_\beta,\Gamma_\beta$ defined in \eqref{cbetadef} and \eqref{Gammabetadef}, and the successive return probabilities to the origin of the random walk with jump distribution given by \eqref{defPbeta}. Theorem~\ref{bounds} makes Parts (2)--(3) quantitative: $(\frac12+o(1))\,\eee^{-2\alpha}\leq\beta_c(\alpha)\leq(2+o(1))\,\eee^{-\alpha/2}$ as $\alpha\to\infty$. It also shows that $\{\alpha<\tilde f(\beta)\}\subset\cE$, and a numerical evaluation of Theorem~\ref{bounds}(b) shows that the part of the dotted curve in Fig.~\ref{Fig:phase-diag} with $\beta\gtrsim0.85$ lies in $\cE$ (see Fig.~\ref{Fig:regions}).

\medskip\noindent
{\bf 3.}
Theorem~\ref{critcurviden} identifies the excess free energy and the phase transition curve in terms of the convergence parameter (the principal eigenvalue). Theorem~\ref{uniqueness-of-nu} shows that the maximisers in the variational formula are unique in $\cE_1$. Contrary to Theorems~\ref{varforexcess}--\ref{bounds} and \ref{order}, these theorems rely on Assumption~\ref{compactness}, except for Theorem~\ref{critcurviden}(a) and for Theorem~\ref{critcurviden}(c) at critical points in $\cR_1\cup\cR_2$.

\medskip\noindent
{\bf 4.}
In Section~\ref{sec:characpd} we take a closer look at both the variational formula and the principal eigenvalue problem. There we also argue that, subject to Assumption~\ref{compactness}, for every $\alpha \in [0,\infty)$,
\begin{equation}
\lim_{\beta\uparrow\beta_c(\alpha)} \kappa^*_{\alpha,\beta} = \kappa^*_{\alpha,\beta_c(\alpha)}
\end{equation}
exists, and that
\begin{equation}
\lim_{\beta\uparrow\beta_c(\alpha)} \frac{\ddd}{\ddd\beta}\tilde{f}(\alpha,\beta) = - C_\alpha \kappa^*_{\alpha,\beta_c(\alpha)}
\end{equation}
with $C_\alpha\in[1,\infty]$ the mean energy deficit per hyperplane at criticality (see \eqref{Calpha} below). 
\begin{itemize}
\item
The phase transition is said to be of \emph{first order} when $\kappa^*_{\alpha,\beta_c(\alpha)}>0$ (which corresponds to the critical polymer visiting order $L$ hyperplanes).
\item
The phase transition is said to be of \emph{higher order} when $\kappa^*_{\alpha,\beta_c(\alpha)}=0$ (which corresponds to the critical polymer visiting $o(L)$ hyperplanes). 
\end{itemize}
Equivalently, since $\rho_{\alpha,\beta}(C)=\infty$ for all $C<0$ (Theorem~\ref{order}(a)), the transition is of first order if and only if the right slope of $C\mapsto\log\rho_{\alpha,\beta_c(\alpha)}(C)$ at $C=0$ is finite. Theorem~\ref{order} settles this question, without Assumption~\ref{compactness}, when the critical point in question lies in $\cR_1\cup\cR_2$: the transition is then always of first order. In particular, this holds for $\alpha=0$, where the three-dimensional model reduces to a renewal of two-dimensional patterns, and for all $\alpha\in[0,\alpha_1)$ with $\alpha_1\geq0.12$. 

\begin{remark}{\bf [Large patterns]}
{\rm For $\beta>\beta_c^*$, every pattern pays an energy deficit of at least $\beta\sqrt{|\ell|}$ (Lemma~\ref{deficit} below), so that large patterns have stretched-exponentially small weight and the mean pattern length at criticality is finite. Within $\cR_1\cup\cR_2$ the order of the transition does not depend on the parameters: only the size of the jump in the derivative, $C_\alpha\kappa^*_{\alpha,\beta_c(\alpha)}\in(0,1]$, does. For critical points outside $\cR_1\cup\cR_2$, which by Theorem~\ref{bounds}(a) includes all $\alpha\gtrsim2.5$, the question remains open. There we have $\beta_c(\alpha)<\beta_c^*$, so large patterns are no longer suppressed inside a hyperplane, and only the inter-hyperplane interaction can control them. This is precisely the region where Assumption~\ref{compactness} is not available. We expect the transition to be of first order for all $\alpha$.}\hfill$\spadesuit$
\end{remark}

\medskip\noindent
{\bf 5.}
Theorems \ref{critcurviden}--\ref{uniqueness-of-nu} only apply for $(\alpha,\beta) \in \cE_1 \cup \cC$, while Theorem~\ref{varforexcess} gives a lower bound on all of $\cQ$. We conjecture that the excess free energy $\tilde f(\alpha,\beta)$ is non-analytic at the crossover between $\cE_1$ and $\cE_2$. Indeed, the Markovian representation of the polymer chain fails in the interior of $\cE_2$ (as explained in Remark \ref{remmrn}). We expect that, in the interior of $\cE_2$, a typical trajectory of length $L$ visits $O(L)$ hyperplanes and within each hyperplane follows a \emph{two-dimensional extended trajectory}, i.e., a path made up of vertical stretches whose signs are not necessarily alternating. In $\cE_1$, on the other hand, we expect that a typical trajectory visits $O(L)$ hyperplanes and within each hyperplane follows a \emph{two-dimensional collapsed trajectory}, i.e., a path made up of long vertical stretches with alternating signs.

\medskip\noindent
{\bf 6.}
Since in $\cE_1$ the maximisers of \eqref{varfor} and \eqref{Skvarfor} are unique, we expect that in the limit as $L\to\infty$ the empirical pair distribution of the polymer chain converges in probability under $\bP_L^{\alpha,\beta}$, exponentially fast, to a limiting pair distribution $\nu^*_{\kappa_{\alpha,\beta}^*}$ whose marginal $\bar\nu^*_{\kappa_{\alpha,\beta}^*}$ satisfies $\sum_{\ell\in\Omega} |\ell| \bar\nu^*_{\kappa_{\alpha,\beta}^*}(\ell) = 1/\kappa_{\alpha,\beta}^*$. Proving this requires a large deviation principle for the pair empirical measure, which we do not derive here (see Section~\ref{sec:main}); with such a principle at hand, the Borel-Cantelli lemma upgrades the convergence to almost sure convergence when the polymers of different lengths are coupled independently.

\medskip\noindent
{\bf 7.}
It remains open to give a detailed description of the polymer in the three phases. For the two-dimensional IPDSAW this was achieved in \cite{NGP13}, \cite{CNGP13}, \cite{CP15}, \cite{CP19}, \cite{LP22}. We expect that in the interior of $\cC$ the polymer has a ball-like shape of linear size $L^{1/3}$.

\medskip
The remainder of the paper is devoted to the proof of the main theorems.


\section{Proofs: Variational formula for the excess free energy}
\label{sec:LDP}

\noindent
In this section we prove Theorem~\ref{varforexcess}. Section~\ref{sec:transfer} expresses the generating function of the partition functions $\tilde Z^3_{L,\alpha,\beta}$, $L\in\N$, in terms of powers of the matrix $\mathfrak M_{\alpha,\beta,C}$. Section~\ref{sec:spectral} collects properties of the convergence parameter $\rho_{\alpha,\beta}(C)$. Section~\ref{sec:proofvar} proves Theorem~\ref{varforexcess}. Section~\ref{sec:apriori} contains a priori bounds that are used in Section~\ref{sec:characpd}.


\subsection{Transfer-matrix representation}
\label{sec:transfer}

\noindent
Fix $(\alpha,\beta)\in\cQ$, and abbreviate $T=T_{\alpha,\beta}$ and $\mathfrak M_C=\mathfrak M_{\alpha,\beta,C}$. Attach the factor $\eee^{-C|\ell^j|}$ to the transition leaving $\ell^j$ in \eqref{deff2}. This gives, for $C\in\R$,
\begin{equation}
\label{genfun}
F_{\alpha,\beta}(C):=\sum_{L\in\N}\tilde Z^3_{L,\alpha,\beta}\,\eee^{-CL}
=\sum_{n\in\N_0}\big\langle m_0,\mathfrak M_C^{\,n}\,m_{1,C}\big\rangle,
\end{equation}
where $\langle f,g\rangle=\sum_{\ell\in\Omega}f(\ell)g(\ell)$, $m_0(\ell):=T(\emptyset,\ell)$, $m_{1,C}(\ell):=T(\ell,\emptyset)\,\eee^{-C|\ell|}$, and $n=r-1$. Since $\tilde Z^3_{L,\alpha,\beta}=\eee^{L\tilde f(\alpha,\beta)+o(L)}$, the excess free energy is the abscissa of convergence of $F_{\alpha,\beta}$, i.e.,
\be{abscissa}
F_{\alpha,\beta}(C)<\infty \text{ for } C>\tilde f(\alpha,\beta),\qquad F_{\alpha,\beta}(C)=\infty \text{ for } C<\tilde f(\alpha,\beta).
\ee


\subsection{The convergence parameter}
\label{sec:spectral}

The following technical lemma collects properties of the transfer matrix.

\begin{lemma}{\bf [Convergence parameter]}
\label{lem:spectral}
Fix $(\alpha,\beta)\in\cQ$.
\begin{enumerate}
\item[(i)]
For every $C \in \R$,
\begin{equation}
\label{rhovar}
\log\rho_{\alpha,\beta}(C) = \sup_{ {\nu\in\tilde{\mathcal P}(\Omega\times\Omega)} \atop {\text{finitely supported}} }
\left[\cL_{\alpha,\beta}(\nu)-C\sum_{\ell\in\Omega}\bar\nu(\ell)|\ell|\right].
\end{equation}
In particular, $(\alpha,\beta,C)\mapsto\log\rho_{\alpha,\beta}(C)$ is convex.
\item[(ii)]
If $\Lambda_{\alpha,\beta}(C):=\|\mathfrak M^*_{\alpha,\beta,C}\|_{\ell^2(\Omega)\to\ell^2(\Omega)}<\infty$, then $\rho_{\alpha,\beta}(C)$ equals the spectral radius $r(\mathfrak M^*_{\alpha,\beta,C})$ of $\mathfrak M^*_{\alpha,\beta,C}$ on $\ell^2(\Omega)$. In particular, $\rho_{\alpha,\beta}(C)\leq\Lambda_{\alpha,\beta}(C)$ and $\sum_{n\in\N_0}\|(\mathfrak M^*_{\alpha,\beta,C})^n\|<\infty$ when $\rho_{\alpha,\beta}(C)<1$.
\item[(iii)]
$\Lambda_{\alpha,\beta}(C)\leq\sup_{\ell\in\Omega}G_{\alpha,\beta,C}(\ell)\leq\eee^{-\alpha}\,\Phi_\beta(C)$, where $G_{\alpha,\beta,C}(\ell):=\sum_{\ell'\in\Omega}T_{\alpha,\beta}(\ell,\ell')\,\eee^{-C|\ell'|}$. In particular, $\Lambda_{\alpha,\beta}(C)<\infty$ for $C>\tilde f(\beta)$.
\end{enumerate}
\end{lemma}

\bpr
(i) Let $A$ be an irreducible non-negative matrix on a finite set $E$, with Perron root $\varrho$ and right Perron vector $v>0$. Put $P(x,y)=A(x,y)v(y)/\varrho\,v(x)$, which is a stochastic matrix. For $\nu\in\tilde{\mathcal P}(E\times E)$,
\be{varrep}
\sum_{x,y \in E}\nu(x,y)\log\frac{A(x,y)\,\bar\nu(x)}{\nu(x,y)}
= \log\varrho + \sum_{x,y \in E}\nu(x,y)\log\frac{v(x)}{v(y)} + \sum_{x,y \in E} \nu(x,y)\log\frac{\bar\nu(x)P(x,y)}{\nu(x,y)}.
\ee
The middle sum vanishes because the two marginals of $\nu$ coincide. The last sum is $\leq0$ by Jensen's inequality, with equality for $\nu(x,y)=\bar\nu(x)P(x,y)$ and $\bar\nu$ the invariant distribution of $P$. Hence $\log\varrho$ is the maximum of the left-hand side over $\nu$. Apply this to the restrictions of $\mathfrak M_{\alpha,\beta,C}$ to finite sets $E\uparrow\Omega$: their Perron roots increase to $\rho_{\alpha,\beta}(C)$ \cite[Theorem 6.8]{Seneta81}, which gives \eqref{rhovar}. By \eqref{Texpl}, for fixed $\nu$ the expression in square brackets is affine in $(\alpha,\beta,C)$, and a supremum of affine functions is convex.\\[0.2cm]
(ii) Abbreviate $M=\mathfrak M^*_{\alpha,\beta,C}$, $A=\mathfrak M^\sharp_{\alpha,\beta,C}=JM$ and $B=JAJ=MJ$. Then $A$ and $B$ are bounded, symmetric and positive semi-definite (recall \eqref{Msharp}), and $M^2=JAJA=BA$. Since $M^n(\ell,\ell)=\langle\delta_\ell,M^n\delta_\ell\rangle\leq\|M^n\|$, Gelfand's formula gives $\rho_{\alpha,\beta}(C)\leq r(M)$. For the reverse inequality, note that $r(M)^2=r(BA)=r(A^{1/2}BA^{1/2})$, because $r(XY)=r(YX)$ for bounded operators $X,Y$. The operator $Q:=A^{1/2}BA^{1/2}$ is symmetric and positive semi-definite, so that $r(Q)=\|Q\|=\sup_{g\neq0}\langle g,Qg\rangle/\langle g,g\rangle$. Let $f$ be finitely supported, and put $g=A^{1/2}f\neq0$. Since $A^{1/2}Q^nA^{1/2}=(AB)^nA=JM^{2n+1}$, which has non-negative entries, we get
\be{}
\langle g,Q^ng\rangle=\langle f,JM^{2n+1}f\rangle\leq\langle |f|,JM^{2n+1}|f|\rangle .
\ee
Because all entries of $M$ are strictly positive, we have $M^k(\ell,\ell')\leq M^{k+1}(\ell,\ell)/M(\ell',\ell)$, and hence
\be{}
\limsup_{k\to\infty}M^k(\ell,\ell')^{1/k}\leq\rho_{\alpha,\beta}(C)\qquad\forall\,\ell,\ell'\in\Omega.
\ee
Hence $\langle |f|,JM^{2n+1}|f|\rangle\leq c_{f,\epsilon}\,(\rho_{\alpha,\beta}(C)+\epsilon)^{2n+1}$ for every $\epsilon>0$. On the other hand, by the spectral theorem and Jensen's inequality,
\be{}
\frac{\langle g,Q^ng\rangle}{\langle g,g\rangle}=\int_{[0,\infty)} x^{n}\,\frac{\mu_g(\ddd x)}{\langle g,g\rangle}\geq\bigg(\frac{\langle g,Qg\rangle}{\langle g,g\rangle}\bigg)^n,
\ee
with $\mu_g$ the spectral measure of $Q$ associated with $g$. Letting first $n\to\infty$ and then $\epsilon\downarrow0$, we obtain $\langle g,Qg\rangle\leq\rho_{\alpha,\beta}(C)^2\langle g,g\rangle$. The vectors $g=A^{1/2}f$ with $f$ finitely supported are dense in the closure of the range of $A^{1/2}$, and $Q$ vanishes on the kernel of $A^{1/2}$. Hence $\|Q\|\leq\rho_{\alpha,\beta}(C)^2$, i.e., $r(M)\leq\rho_{\alpha,\beta}(C)$. The last claim follows from Gelfand's formula. (When $M$ is symmetric this argument reduces to $\rho_{\alpha,\beta}(C)=\|M\|$; see \cite[Lemma 10.1]{Woess00}.)\\[0.2cm]
(iii) Since $J$ is unitary, $\Lambda_{\alpha,\beta}(C)=\|\mathfrak M^\sharp_{\alpha,\beta,C}\|$. Apply Schur's test to the symmetric matrix $\mathfrak M^\sharp_{\alpha,\beta,C}$ with the test vector $h(\ell)=\sqrt{w(\ell)\,\eee^{-C|\ell|}}$. By \eqref{transmat} and \eqref{Msharp}, and since $h(\tilde\ell)=h(\ell)$, we have
\be{}
(\mathfrak M^\sharp_{\alpha,\beta,C}h)(\ell)=h(\ell)\,G_{\alpha,\beta,C}(\tilde\ell),\qquad\ell\in\Omega.
\ee
Moreover, by \eqref{wident},
\be{}
G_{\alpha,\beta,C}(\ell)\leq\frac{c_\beta}{\eee^{\alpha}}\sum_{\ell'\in\Omega}w(\ell')\,\eee^{-C|\ell'|}=\eee^{-\alpha}\,\Phi_\beta(C),
\ee
which settles the bound.
\epr


\subsection{Proof of the variational formula}
\label{sec:proofvar}

\noindent
In this section we prove Theorem~\ref{varforexcess}.

\medskip\noindent
{\bf Lower bound.} Suppose that $s(\alpha,\beta)>0$ and let $0<C<s(\alpha,\beta)$. Then there exist $\kappa\in(0,1]$ and a finitely supported $\nu$ with $\sum_\ell\bar\nu(\ell)|\ell|=1/\kappa$ and $\cL_{\alpha,\beta}(\nu)>C/\kappa$. By Lemma~\ref{lem:spectral}(i), $\rho_{\alpha,\beta}(C)>1$. Since, by \eqref{genfun},
\be{}
F_{\alpha,\beta}(C)\geq m_0(\ell)\,\mathfrak M^n_{\alpha,\beta,C}(\ell,\ell)\,m_{1,C}(\ell)\qquad\forall\,n\in\N,\,\ell\in\Omega,
\ee
we get $F_{\alpha,\beta}(C)=\infty$, and hence $\tilde f(\alpha,\beta)\geq C$ by \eqref{abscissa}. Let $C\uparrow s(\alpha,\beta)$, and recall that $\tilde f(\alpha,\beta)\geq0$.

\medskip\noindent
{\bf Upper bound.} Let $C>\max\{s(\alpha,\beta),\tilde f(\beta)\}$. Every finitely supported $\nu$ satisfies $\cL_{\alpha,\beta}(\nu)\leq s(\alpha,\beta)\,m(\nu)$, where $m(\nu):=\sum_\ell\bar\nu(\ell)|\ell|\geq1$. Hence Lemma~\ref{lem:spectral}(i) gives $\log\rho_{\alpha,\beta}(C)\leq s(\alpha,\beta)-C<0$. Moreover, by Lemma~\ref{lem:spectral}(iii), $\Lambda_{\alpha,\beta}(C)<\infty$, and so $\sum_{n\in\N_0}\|(\mathfrak M^*_{\alpha,\beta,C})^n\|<\infty$ by Lemma~\ref{lem:spectral}(ii). Write $\mathfrak M_{\alpha,\beta,C}=D^{-1}\mathfrak M^*_{\alpha,\beta,C}D$ with $D$ as below \eqref{Mstar}. Then \eqref{genfun} becomes
\be{}
F_{\alpha,\beta}(C)=\sum_{n\in\N_0}\big\langle a,(\mathfrak M^*_{\alpha,\beta,C})^n a\big\rangle
\ee
with
\be{}
a(\ell):=(D^{-1}m_0)(\ell)=(D\,m_{1,C})(\ell)=\frac{c_\beta}{\eee^\alpha}\,\sqrt{w(\ell)}\,\eee^{-\frac{\alpha+C}{2}|\ell|}.
\ee
Here $\langle a,a\rangle=\frac{c_\beta}{\eee^{2\alpha}}\Phi_\beta(\alpha+C)<\infty$, because $\alpha+C>\tilde f(\beta)$. Hence $F_{\alpha,\beta}(C)\leq\langle a,a\rangle\sum_{n}\|(\mathfrak M^*_{\alpha,\beta,C})^n\|<\infty$, and therefore $\tilde f(\alpha,\beta)\leq C$ by \eqref{abscissa}. Let $C\downarrow\max\{s(\alpha,\beta),\tilde f(\beta)\}$.

\medskip\noindent
{\bf Equality.} If $s(\alpha,\beta)\geq\tilde f(\beta)$, then \eqref{varforineq} reduces to \eqref{varforeq}. If $\tilde f(\alpha,\beta)>\tilde f(\beta)$, then the upper bound in \eqref{varforineq} forces $s(\alpha,\beta)\geq\tilde f(\alpha,\beta)>\tilde f(\beta)$.
\qed

\begin{remark}{\bf [Role of the assumption]}
{\rm The gap between the lower and the upper bound in \eqref{varforineq} only concerns values $C<\tilde f(\beta)$. For these values, the inter-hyperplane interaction must be used to control large patterns, i.e., to show that $\mathfrak M^*_{\alpha,\beta,C}$ is bounded. This is the content of Assumption~\ref{compactness}, although boundedness alone already suffices here (see Lemma~\ref{lem:crossing}(ii) below).}\hfill$\spadesuit$
\end{remark}

The same arguments give the following lemma, which links the free energy to the convergence parameter without any assumption. It is used in Sections~\ref{sec:subregions}--\ref{sec:order}.

\begin{lemma}{\bf [Free energy and convergence parameter]}
\label{lem:crossing}
Fix $(\alpha,\beta)\in\cQ$, and abbreviate $s=s(\alpha,\beta)$ and $\rho(C)=\rho_{\alpha,\beta}(C)$.
\begin{enumerate}
\item[(i)]
If $0\leq C<s$, then $\rho(C)>1$. If $C>s$, then $\rho(C)\leq\eee^{-(C-s)}<1$.
\item[(ii)]
Suppose that there exists a $C_0\in[0,\infty)$ such that $\mathfrak M^*_{\alpha,\beta,C}$ is bounded on $\ell^2(\Omega)$ for every $C>C_0$, and $\alpha+C_0\geq\tilde f(\beta)$. Then $\tilde f(\alpha,\beta)\leq\max\{s,C_0\}$. In particular, if $C_0<\tilde f(\alpha,\beta)$, then $\tilde f(\alpha,\beta)=s$.
\item[(iii)]
Suppose that $\tilde f(\alpha,\beta)=s>0$ and that $\rho$ is finite on a neighbourhood of $s$. Then $\tilde f(\alpha,\beta)$ is the unique solution $C$ of the equation $\rho(C)=1$.
\item[(iv)]
If $(\alpha,\beta)\in\cC$, then $\rho(0)\leq1$. Moreover, $\rho_{\alpha,\beta'}(0)\leq\eee^{-(\beta'-\beta)}\rho_{\alpha,\beta}(0)$ for $\beta'>\beta$, so that $\rho_{\alpha,\beta}(0)<1$ for every $\beta>\beta_c(\alpha)$.
\item[(v)]
Fix $\alpha\in[0,\infty)$, and suppose that there exists an $\eta\in(0,\beta_c(\alpha))$ such that $\rho_{\alpha,\beta}(0)<\infty$ and $\tilde f(\alpha,\beta)=s(\alpha,\beta)$ for all $\beta\in[\beta_c(\alpha)-\eta,\beta_c(\alpha))$. Then $\beta_c(\alpha)$ is the unique solution $\beta\in[0,\infty)$ of the equation $\rho_{\alpha,\beta}(0)=1$.
\end{enumerate}
\end{lemma}

\bpr
(i) If $0\leq C<s$, then $s=\sup_\kappa\kappa S_{\alpha,\beta}(\kappa)$, and there is a finitely supported $\nu$ with $\cL_{\alpha,\beta}(\nu)>C\,m(\nu)$, so that $\log\rho(C)>0$ by \eqref{rhovar}. If $C>s$, then, as in the proof of the upper bound, $\cL_{\alpha,\beta}(\nu)-C\,m(\nu)\leq(s-C)\,m(\nu)\leq s-C$ for every finitely supported $\nu$, because $m(\nu)\geq1$.\\[0.2cm]
(ii) Let $C>\max\{s,C_0\}$. Then $\rho(C)<1$ by (i), and $\mathfrak M^*_{\alpha,\beta,C}$ is bounded, so that $\sum_{n\in\N_0}\|(\mathfrak M^*_{\alpha,\beta,C})^n\|<\infty$ by Lemma~\ref{lem:spectral}(ii). Moreover, $\langle a,a\rangle=\frac{c_\beta}{\eee^{2\alpha}}\Phi_\beta(\alpha+C)<\infty$, because $\alpha+C>\alpha+C_0\geq\tilde f(\beta)$. As in the proof of the upper bound, $F_{\alpha,\beta}(C)<\infty$, and so $\tilde f(\alpha,\beta)\leq C$ by \eqref{abscissa}. Let $C\downarrow\max\{s,C_0\}$. The last claim follows because $s\leq\tilde f(\alpha,\beta)$ by Theorem~\ref{varforexcess}.\\[0.2cm]
(iii) By Lemma~\ref{lem:spectral}(i), $C\mapsto\log\rho(C)$ is convex, and so it is continuous on the interior of the set where it is finite. Hence (i) gives $\rho(s)=1$. Uniqueness follows because $C\mapsto\rho(C)$ is strictly decreasing where it is finite.\\[0.2cm]
(iv) If $(\alpha,\beta)\in\cC$, then $s=0$ by Theorem~\ref{varforexcess}, and so $\log\rho(C)\leq-C$ for $C>0$ by (i). By \eqref{rhovar}, $C\mapsto\log\rho(C)$ is a supremum of affine functions, and hence is lower semicontinuous. Therefore $\log\rho(0)\leq\liminf_{C\downarrow0}\log\rho(C)\leq0$. Next, since $|\ell'|-H(\ell')\geq N_{\ell'}\geq1$, \eqref{Texpl} gives $\mathfrak M_{\alpha,\beta',0}\leq\eee^{-(\beta'-\beta)}\mathfrak M_{\alpha,\beta,0}$ entrywise, which yields the second claim. Since $(\alpha,\beta_c(\alpha))\in\cC$, the third claim follows.\\[0.2cm]
(v) Abbreviate $\beta_c=\beta_c(\alpha)$ and $g(\beta)=\log\rho_{\alpha,\beta}(0)$. By Lemma~\ref{lem:spectral}(i) and (iv), $\beta\mapsto g(\beta)$ is convex and non-increasing. For $\beta\in[\beta_c-\eta,\beta_c)$ we have $s(\alpha,\beta)=\tilde f(\alpha,\beta)>0$, so that $g(\beta)\in(0,\infty)$ by (i) with $C=0$. Since $g\leq0$ on $[\beta_c,\infty)$ by (iv), $g$ is finite on $[\beta_c-\eta,\infty)$, which contains a neighbourhood of $\beta_c$. Hence $g$ is continuous at $\beta_c$, and $g(\beta_c)=\lim_{\beta\uparrow\beta_c}g(\beta)\geq0$. Together with (iv), this gives $g(\beta_c)=0$. For $\beta>\beta_c$ we have $g(\beta)<0$ by (iv). For $\beta<\beta_c$, pick $\beta'\in[\max\{\beta,\beta_c-\eta\},\beta_c)$, to get $g(\beta)\geq g(\beta')>0$.
\epr


\subsection{A priori bounds}
\label{sec:apriori}

\begin{lemma}{\bf [A priori bounds]}
\label{boundedness}
For every $(\alpha,\beta)\in\cQ$,
\be{Tbds}
1\geq T_{\alpha,\beta}(\ell,\ell')\geq\eee^{-\alpha-\beta|\ell'|-\frac{\alpha}{2}(|\ell|+|\ell'|)},\qquad(\ell,\ell')\in\Omega^2 .
\ee
If, moreover, $\alpha>2\tilde f(\beta)$, then there exists a $\Theta_{\alpha,\beta} \in (0,\infty)$ such that
\begin{equation}
\label{boundedGK}
\begin{aligned}
&-\Theta_{\alpha,\beta} \,|\ell| \leq \log G_{\alpha,\beta}(\ell) \leq \Theta_{\alpha,\beta} \,|\ell|, \quad \ell \in \Omega,\\
&-\Theta_{\alpha,\beta} \,(|\ell |+|\ell'|) \leq \log K_{\alpha,\beta}(\ell,\ell') \leq 0, \quad (\ell, \ell')\in \Omega^2.
\end{aligned}
\end{equation}
\end{lemma}

\bpr
The bounds in \eqref{Tbds} follow from \eqref{Texpl}, because $0\leq|\ell'|-H(\ell')\leq|\ell'|$ and $|S(\tilde\ell)\Delta S(\ell')|\leq|\ell|+|\ell'|$. We know from \eqref{finiteGab} that for $\alpha>2 \tilde f(\beta)$ there exists a $c>0$ such that $G_{\alpha,\beta}(\ell) \leq c\, \eee^{\frac{\alpha}{2}|S(\ell)|}=c\,\eee^{\frac{\alpha}{2}|\ell|}$ for all $\ell \in \Omega$ (recall \eqref{equalsitestep}). For the lower bound, restrict the sum in \eqref{transmat2} to $\ell'=\tilde\ell$, to get
\be{lboundg}
G_{\alpha,\beta}(\ell)\geq T_{\alpha,\beta}(\ell,\tilde\ell)=\eee^{-\alpha-\beta(|\ell|-H(\ell))}\geq\eee^{-\alpha-\beta|\ell|}.
\ee
This proves the first line of \eqref{boundedGK}. The upper bound in the second line holds because $K_{\alpha,\beta}$ is stochastic. The lower bound follows from $\log K_{\alpha,\beta}(\ell,\ell')=\log T_{\alpha,\beta}(\ell,\ell')-\log G_{\alpha,\beta}(\ell)$, \eqref{Tbds} and the first line, because $|\ell|\geq1$.
\epr


\section{Proofs: Properties of the phase diagram}
\label{sec:propphd}

\noindent
In this section we prove Theorem~\ref{critcurv}(1)--(4) and Theorem~\ref{bounds}. The proof of Theorem~\ref{critcurv} is given in Section~\ref{sec:critcurv}. Part (2) of Theorem~\ref{critcurv} relies on Lemma~\ref{posf} below and on Lemma~\ref{boundG} below, the latter being a consequence of Theorem~\ref{bounds}(a). The proof of Theorem~\ref{bounds} is given in Section~\ref{sec:proofbounds}.


\subsection{Critical curve}
\label{sec:critcurv}

\bpr
(1) For every $\alpha\geq 0$, since $\beta\mapsto \tilde f(\alpha,\beta)$ is continuous and non-increasing, we have
\be{critcurve}
\{\beta\geq 0\colon\, \tilde f(\alpha,\beta)=0\} = [\beta_c(\alpha),\infty)
\ee
with
\be{}
\beta_c(\alpha) := \inf\{\beta \geq 0\colon\, \tilde f(\alpha,\beta)=0\} \in [0,\infty).
\ee
Here $\beta_c(\alpha)\leq\beta_c(0)<\infty$ by Part (4) below and the monotonicity of $\alpha\mapsto\tilde f(\alpha,\beta)$.

\medskip\noindent
(2)--(3) The fact that $\alpha\mapsto \tilde f(\alpha,\beta)$ is non-increasing combined with \eqref{critcurve} implies that $\alpha\mapsto \beta_c(\alpha)$ is non-increasing. The convexity of the set $\cC$ implies that $\alpha\mapsto \beta_c(\alpha)$ is convex, and hence continuous on $(0,\infty)$. Since $(\alpha,\beta)\mapsto\tilde f(\alpha,\beta)$ is continuous on $\cQ$, including its boundary (see Section~\ref{sec:threeIPDSAW}), the set $\cC$ is closed, so that $\alpha\mapsto\beta_c(\alpha)$ is lower semicontinuous. Together with monotonicity, this gives continuity at $\alpha=0$. It remains to show that $\beta_c(\alpha)>0$ for all $\alpha\in[0,\infty)$, which follows from Lemma~\ref{posf} below together with the continuity of $\beta\mapsto\tilde f(\alpha,\beta)$ at $\beta=0$, and that $\lim_{\alpha\to\infty}\beta_c(\alpha)=0$, which is the content of Lemma~\ref{boundG} below.

\begin{lemma}{\bf [Transverse localisation]}
\label{posf}
$\tilde f(\alpha,0) > 0$ for $\alpha\in [0,\infty)$.
\end{lemma}

\begin{proof}
Pick  $L\in \N$ such that $\tfrac14 \sqrt{L}\in\N$, and put $k=\tfrac12\sqrt{L}$, so that $k \in2\N$. Let $\hat\ell$ be the path of length $L$ that visits $\sqrt{L}$ hyperplanes and in each hyperplane traces a path with $k$ vertical stretches of alternating signs and unit length, the first positive and the last negative, i.e.,
$$
\hat \ell := \big(\hat \ell^1,\dots,\hat \ell^{\sqrt{L}}\big) \in O\big(\sqrt{L}, (k,\dots,k), \big(\sqrt{L},\dots,\sqrt{L}\,\big)\big)
$$
(recall \eqref{deffamtraj}) with
\be{defhatl}
\hat\ell^j := (\hat \ell^j_i)_{i=1}^k = \big((-1)^{i-1}\big)_{i=1}^k, \qquad j\in \{1,\dots,\sqrt{L}\,\}.
\ee
For notational convenience we write $\ell^j$ instead of $\hat \ell^j$. We compute the number of self-touchings in $\hat \ell$ between the hyperplanes. To that end we build $\hat \ell$ in such a way that $S(\tilde \ell^j)=S(\ell^{j+1})$ for $1\leq j \leq \sqrt{L}-1$. Thus,
\be{comphaltlti}
\alpha\sum_{j=1}^{\sqrt{L}-1} H(\ell^j,\ell^{j+1}) = \alpha (\sqrt{L}-1)^2.
\ee
Next, pick $\epsilon>0$ and build a subset $\mathfrak{W}_{\gep,L(1+2\gep)}$ of $\cW_{L(1+2\gep)}$ as follows. In each hyperplane visited by $\hat\ell$, consider the $\tfrac12 k$ pairs of consecutive vertical stretches (each of the form $(1,-1)$). In total there are $\sqrt{L} \times \tfrac14\sqrt{L}$ such pairs. Choose $\gep L$ pairs and increase the length of their vertical stretches by $1$ (to the form $(2,-2)$). In this way we obtain $\binom{L/4}{\gep L}$ new paths, of total length $L(1+2\gep)$, constituting the subset $\mathfrak{W}_{\gep,L(1+2\gep)}$. Comparing the number of self-touchings between hyperplanes in a given $\bs{\ell} \in\mathfrak{W}_{\gep,L(1+2\gep)}$ with that of $\hat \ell$, we observe that every pair of consecutive vertical stretches that was enlarged when going from $\hat \ell$ to $\bs{\ell}$ induces a loss of at most $4$ self-touchings. Therefore (recall \eqref{comphaltlti})
\be{comphaltl}
\alpha \sum_{j=1}^{\sqrt{L}-1} H(\ell^j,\ell^{j+1}) \geq \alpha (\sqrt{L}-1)^2-4\alpha
\gep L\geq \alpha(1+2\gep) L-c\gep L,
\ee
for $L$ large enough, with $c=7\alpha$ (in particular, $c$ does not depend on $\gep$ and $L$).

Next, we bound $Z^3_{L(1+2\epsilon),\alpha,0}$ from below by restricting its summation to $\mathfrak{W}_{\gep,L(1+2\gep)}$. As explained above, the latter contains $\binom{L/4}{\gep L}$ paths, so that with the help of \eqref{comphaltl} we obtain
\be{Z3comp}
Z^3_{L(1+2\epsilon),\alpha,0} \geq \binom{L/4}{\epsilon L}\,  \eee^{\alpha (1+2\gep) L-c\gep L}
\geq \binom{L/4}{\epsilon L/4}\, \eee^{\alpha (1+2\gep) L-c \gep L},
\ee
where the last inequality holds for $\gep\leq\frac18$.
By Stirling's formula, there exists a $C>0$ such that, for every $\gep>0$ and $n$ large enough,
\be{stirl}
\binom{n}{\gep n} \geq \frac{C}{\sqrt{\gep (1-\gep) n}}\, \eee^{-n [\gep \log \gep+(1-\gep) \log(1-\gep)]}.
\ee
Moreover, there exists an $\gep_0>0$ such that $-\gep \log \gep-(1-\gep) \log(1-\gep)\geq -\frac12 \gep \log \gep$ for all $\gep \in (0,\gep_0]$. Therefore we can pick $\gep_1 \in (0,\gep_0]$ such that $-\frac18 \gep_1 \log \gep_1 > c \gep_1$. It now suffices to combine \eqref{Z3comp} with $\gep = \gep_1$ and \eqref{stirl} with $\gep = \gep_1$ and $n = \tfrac14 L$, to conclude that, for $L$ large enough, the exponential growth rate of  $Z^3_{L(1+2\epsilon),\alpha,0}$ is larger than $\alpha$. Consequently, $\tilde f(\alpha,0) > 0$.
\end{proof}

\medskip\noindent
\begin{remark}{\bf [Lower bound on excess free energy without interaction inside hyperplanes]}
{\rm The proof of Theorem~\ref{bounds}(c) gives a quantitative version of Lemma~\ref{posf}: $\tilde f(\alpha,0)\geq\frac15\log(1+\eee^{-2\alpha})>0$.}\hfill$\spadesuit$
\end{remark}

\begin{lemma}{\bf [A priori bound]}
\label{boundG}
For every $\beta \in (0,\infty)$ there exists an $\alpha \in [0,\infty)$ such that
\begin{equation}
G_{\alpha,\beta}(\ell) \leq 1 \qquad \forall\, \ell\in \Omega,
\end{equation}
and therefore $(\alpha,\beta) \in \cC$. Consequently, $\lim_{\alpha\to\infty}\beta_c(\alpha)=0$.
\end{lemma}

\bpr
Fix $\beta>0$. As $\alpha\to\infty$, $\sigma_\alpha=\coth(\alpha/4)\downarrow1$ and $\tau_\alpha\downarrow0$, so that $\Psi(\alpha,\beta)\to0$ (recall \eqref{defPsi}). Hence $\Psi(\alpha,\beta)\leq1$ for $\alpha$ large enough, and the claim follows from \eqref{supGPsi} and \eqref{ZtildebdG} in the proof of Theorem~\ref{bounds}(a) in Section~\ref{sec:proofbounds}. Since $\beta>0$ is arbitrary and $\alpha\mapsto\beta_c(\alpha)$ is non-increasing, $\lim_{\alpha\to\infty}\beta_c(\alpha)=0$.
\epr

\medskip\noindent
(4) We compute $\beta_c(0)$. Returning to \eqref{deff}, we consider the case $\alpha = 0$, $\beta \in (0,\infty)$ and use \eqref{partfunplan3} to write the partition function as
\begin{equation}
\label{partfunvaxis}
\frac{\tilde Z^3_{L,0,\beta}}{c_\beta}=Z^3_{L,0,\beta}\, \eee^{-\beta L}
= \sum_{r=1}^L \sum_{t_1+\dots+t_r=L} \prod_{j=1}^r Z^2_{t_j,\beta}\,\eee^{-\beta t_j}
= \sum_{r=1}^L \sum_{t_1+\dots+t_r=L} \prod_{j=1}^r \tilde Z^2_{t_j,\beta}.
\end{equation}
The exponential growth rate of the right-hand side is strictly positive if and only if $\sum_{t \in \N} \tilde Z^2_{t,\beta}>1$. Moreover, by using the random walk representation in \eqref{partfunplan3} we obtain
\begin{equation}
\label{critbzero}
\sum_{t \in \N} \tilde Z^2_{t,\beta}
= \sum_{t \in \N} c_\beta  \sum_{N=1}^t \Gamma_\beta^N \bP_\beta(V_{N+1}=0, G_N(V)=t-N)
= c_\beta \sum_{N \in \N} \Gamma_\beta^N \bP_\beta(V_{N+1}=0).
\end{equation}
By \eqref{wident}, $c_\beta\Gamma_\beta^N\bP_\beta(V_{N+1}=0)=\sum_{\ell\in\cR_N}c_\beta\,w(\ell)=\sum_{\ell\in\cR_N}\eee^{-\beta(|\ell|-H(\ell))}$, which is strictly decreasing in $\beta$ because $|\ell|-H(\ell)\geq N\geq1$. Hence $\beta \mapsto c_\beta \sum_{N=1}^\infty \Gamma_\beta^N \bP_\beta(V_{N+1}=0)$ is strictly decreasing, is finite on $(\beta_c^*,\infty)$, tends to $\infty$ as $\beta\downarrow\beta_c^*$ (because $\Gamma_\beta\to1$ and $\bP_\beta(V_{N+1}=0)\asymp N^{-1/2}$), and tends to $0$ as $\beta\to\infty$. Therefore  \eqref{critbzero} tells us that $\beta_c(0)$ is the unique value of $\beta$ such that
\be{}
c_\beta \sum_{N \in \N} \Gamma_\beta^N \, \bP_\beta(V_{N+1}=0)=1.
\ee
An immediate consequence is that $\beta_c(0)>\beta_c^*$. Writing $\bP_\beta(V_{N+1}=0)=\frac{1}{2\pi}\int_{-\pi}^{\pi}\varphi_\beta(\theta)^{N+1}\,\ddd\theta$ with $\varphi_\beta(\theta)=(1-q)^2/(1-2q\cos\theta+q^2)$, $q=\eee^{-\beta/2}$, the characteristic function of $V_1$, we see that the left-hand side of \eqref{defbc0} equals $\frac{c_\beta}{2\pi}\int_{-\pi}^{\pi}\frac{\Gamma_\beta\varphi_\beta(\theta)^2}{1-\Gamma_\beta\varphi_\beta(\theta)}\,\ddd\theta$. A numerical evaluation gives $\beta_c(0)\approx1.4047$.
\epr


\subsection{Bounds on the critical curve}
\label{sec:proofbounds}

\noindent
In this section we prove Theorem~\ref{bounds}. For $\ell\in\Omega$ and $j\in\N_0$, let $I_j(\ell):=\{\ell_{[1,j]}\wedge\ell_{[1,j+1]},\dots,\ell_{[1,j]}\vee\ell_{[1,j+1]}\}$ for $j<N_\ell$ (recall \eqref{defaltSell}), and $I_j(\ell):=\emptyset$ for $j\geq N_\ell$. Then $S(\ell)=\bigcup_{j}\{j\}\times I_j(\ell)$, and hence
\be{Deltacol}
|S(\ell)\Delta S(\ell')|=\sum_{j\in\N_0}\big|I_j(\ell)\Delta I_j(\ell')\big|,\qquad\ell,\ell'\in\Omega.
\ee
We begin with a trivial counting lemma.

\begin{lemma}{\bf [Column counting]}
\label{lem:column}
Let $I=\{a,\dots,b\}$ be a non-empty interval of integers and $h\in\Z$. For $x\in\Z$, let $J_{h,x}$ be the interval of integers with end-points $h$ and $h+x$, and put $D(x):=|I\Delta J_{h,x}|$. Then $|\{x\in\Z\colon\,D(x)\leq n\}|\leq2n+1$ for all $n\in\N_0$. Consequently, for every $\gamma>0$,
\be{colbound}
\sum_{x\in\Z}\eee^{-\gamma D(x)}\leq\sum_{k\in\Z}\eee^{-\gamma|k|}=\coth(\gamma/2),
\ee
with equality when $h\in\{a,b\}$. For $I=\emptyset$, $D(x)=|x|+1$ and $\sum_{x\in\Z}\eee^{-\gamma D(x)}=\eee^{-\gamma}\coth(\gamma/2)$.
\end{lemma}

\bpr
Put $m=b-a$. \emph{Case $h\in I$.} Let $s=h-a$ and $s'=b-h$. For $x\geq0$, $D(x)=s+|x-s'|$, and for $x\leq0$, $D(x)=s'+|x+s|$. Hence $|\{x\geq0\colon D(x)\leq n\}|\leq n-s+s'+1$ and $|\{x<0\colon D(x)\leq n\}|\leq n-s'+s$ (both sets are empty when the right-hand side is negative), so the total is at most $2n+1$. \emph{Case $h<a$.} Let $d=a-h\geq1$. For $x<0$ and for $0\leq x<d$, the intervals are disjoint and $D(x)=m+2+|x|$. For $x\geq d$, $D(x)=d+|h+x-b|$ with $h+x-b\geq-m$. The three counts are at most $(n-m-2)_+$, $\min\{d,(n-m-1)_+\}$ and $\min\{n-d+m+1,\,2(n-d)+1\}_+$, respectively. If $n\geq m+2$, then the total is at most $(n-m-2)+\min\{d,n-m-1\}+(n-d+m+1)\leq 2n-1$. If $n\leq m+1$, then the first two counts vanish and the total is at most $2(n-d)+1\leq2n-1$. The case $h>b$ is symmetric.

The bound in \eqref{colbound} follows via summation by parts:
\be{}
\sum_x\eee^{-\gamma D(x)}=\sum_{n\in\N_0}|\{x\colon D(x)\leq n\}|\,(\eee^{-\gamma n}-\eee^{-\gamma(n+1)}).
\ee
For $h=a$ we compute $\sum_x\eee^{-\gamma D(x)}=\coth(\gamma/2)$ directly, for every $m$.
\epr

We proceed with an estimate of entropy.

\begin{lemma}{\bf [Entropic estimate]}
\label{entropy}
For every $\ell\in\Omega\cup\{\emptyset\}$ (with $N_\emptyset=0$), $\gamma>0$ and $N'\in\N$,
\be{entropyest}
\sum_{\ell'\in\cR_{N'}}\eee^{-\gamma|S(\ell)\Delta S(\ell')|}\leq
\begin{cases}
\coth(\gamma/2)^{N'}\,\eee^{-\gamma(N_\ell-N')}, &N'\leq N_\ell,\\
\coth(\gamma/2)^{N_\ell}\,\tau(\gamma)^{N'-N_\ell}, &N'>N_\ell,
\end{cases}
\qquad \tau(\gamma):=\eee^{-\gamma}\coth(\gamma/2).
\ee
In particular, if $\gamma>\log(1+\sqrt{2})=\tilde f(0)$, then $\tau(\gamma)<1$ and
\be{entropysum}
\sum_{\ell'\in\Omega}\eee^{-\gamma|S(\ell)\Delta S(\ell')|}\leq B_\gamma\,\coth(\gamma/2)^{N_\ell},
\qquad B_\gamma:=\frac{1}{1-\eee^{-\gamma}}+\frac{\tau(\gamma)}{1-\tau(\gamma)}.
\ee
\end{lemma}

\bpr
Encode $\ell'\in\cR_{N'}$ by its successive heights $h'_0=0$, $h'_{j+1}=h'_j+\ell'_{j+1}$. Given $h'_j$, the choice of $x=\ell'_{j+1}$ determines $I_j(\ell')=J_{h'_j,x}$. By Lemma~\ref{lem:column}, the sum over $x$ of $\eee^{-\gamma|I_j(\ell)\Delta I_j(\ell')|}$ is at most $\coth(\gamma/2)$ when $j<N_\ell$, and equals $\tau(\gamma)$ when $j\geq N_\ell$, uniformly in $h'_j$. Use \eqref{Deltacol} and sum successively over $\ell'_{N'},\ell'_{N'-1},\dots,\ell'_1$. If $N'<N_\ell$, then the columns $j\in\{N',\dots,N_\ell-1\}$ contribute the factor $\eee^{-\gamma\sum_{j\geq N'}|I_j(\ell)|}\leq\eee^{-\gamma(N_\ell-N')}$, which proves \eqref{entropyest}. For \eqref{entropysum}, sum over $N'$, and use $\coth(\gamma/2)\geq1$. Finally, $\tau(\gamma)<1$ if and only if $\eee^{-2\gamma}+2\eee^{-\gamma}<1$, i.e., $\eee^{-\gamma}<\sqrt{2}-1$.
\epr

\begin{remark}{\bf [Need for exponential factor]}
{\rm The exponential factor in $N_\ell$ in \eqref{entropysum} cannot be avoided. Let $\ell=(1,-1,1,-1,\dots)\in\cL_{N,2N}$ with $4\mid N$. For $i\equiv1 \pmod 4$, replacing $(\ell_i,\ell_{i+1})=(1,-1)$ by $(2,-2)$ only adds the site at height $2$ to the columns $i-1$ and $i$. Hence these $N/4$ modifications are independent, each increases $|S(\ell)\Delta S(\ell')|$ by $2$, and
\be{}
\sum_{\ell'\in\Omega}\eee^{-\gamma|S(\ell)\Delta S(\ell')|}\geq(1+\eee^{-2\gamma})^{N/4}\qquad\forall\,\gamma>0.
\ee
In particular, a bound of the form $|\{\ell'\in\Omega\colon|S(\ell)\Delta S(\ell')|=k\}|\leq\eee^{\tilde f(0)k+o(k)}\,\eee^{o(|\ell|)}$ fails when $k$ is proportional to $|\ell|$. Instead, \eqref{entropysum} gives $|\{\ell'\in\Omega\colon|S(\ell)\Delta S(\ell')|=k\}|\leq B_\gamma\,\eee^{\gamma k}\coth(\gamma/2)^{N_\ell}$ for every $\gamma>\tilde f(0)$.}\hfill$\spadesuit$
\end{remark}

\begin{proof}[Proof of Theorem~\ref{bounds}]
(a) By \eqref{Texpl} and \eqref{wident}, $T_{\alpha,\beta}(\ell,\ell')\leq\eee^{-\alpha}\eee^{-\beta N_{\ell'}}\eee^{-\frac{\alpha}{2}|S(\tilde\ell)\Delta S(\ell')|}$ for $\ell\in\Omega\cup\{\emptyset\}$ and $\ell'\in\Omega$. Apply \eqref{entropyest} to $\tilde\ell$ (note that $N_{\tilde\ell}=N_\ell$) with $\gamma=\alpha/2$, so that $\coth(\gamma/2)=\sigma_\alpha$ and $\tau(\gamma)=\tau_\alpha$. With $N=N_\ell$, this gives
\be{supGPsi}
G_{\alpha,\beta}(\ell)\leq\eee^{-\alpha}\bigg[\sum_{N'=1}^{N}(\eee^{-\beta}\sigma_\alpha)^{N'}+(\eee^{-\beta}\sigma_\alpha)^{N}\sum_{m\in\N}(\eee^{-\beta}\tau_\alpha)^m\bigg]\leq\Psi(\alpha,\beta),
\qquad \ell\in\Omega\cup\{\emptyset\}.
\ee
Since $T_{\alpha,\beta}(\ell,\emptyset)\leq c_\beta\eee^{-\alpha}$, summation of \eqref{deff2} successively over $\ell^r,\ell^{r-1},\dots,\ell^1$ yields
\be{ZtildebdG}
\tilde Z^3_{L,\alpha,\beta}\leq c_\beta\,\eee^{-\alpha}\sum_{r=1}^L\Big(\sup_{\ell\in\Omega\cup\{\emptyset\}}G_{\alpha,\beta}(\ell)\Big)^r.
\ee
Hence $\Psi(\alpha,\beta)\leq1$ implies $\tilde Z^3_{L,\alpha,\beta}\leq c_\beta L$ and $\tilde f(\alpha,\beta)=0$. For the asymptotics, note that $\Psi(\alpha,\beta)<\infty$ requires $\beta>\log\sigma_\alpha=(2+o(1))\eee^{-\alpha/2}$. Conversely, for $\beta=\log\sigma_\alpha+2\eee^{-\alpha}$ we have $1-\eee^{-\beta}\sigma_\alpha=(2+o(1))\eee^{-\alpha}$, so that $\Psi(\alpha,\beta)\to\frac12$ as $\alpha\to\infty$.\\[0.2cm]
(b) Use $|S(\tilde\ell)\Delta S(\ell')|\leq|\ell|+|\ell'|$ in every factor of \eqref{deff2}, with $|\emptyset|=0$. By \eqref{wident}, this gives
\be{}
\tilde Z^3_{L,\alpha,\beta}\geq\frac{c_\beta}{\eee^{\alpha}}\sum_{r=1}^L\ \sum_{t_1+\dots+t_r=L}\ \prod_{j=1}^r K(t_j),
\qquad K(t):=\eee^{-\alpha}\,\tilde Z^2_{t,\beta}\,\eee^{-\alpha t}.
\ee
The right-hand side is a renewal sum. Its exponential growth rate is strictly positive when $\sum_{t\in\N}K(t) = \eee^{-\alpha}\Phi_\beta(\alpha)>1$. If $\alpha<\tilde f(\beta)$, then $\Phi_\beta(\alpha)=\infty$. For $\alpha=0$ the inequality is an equality, and we recover \eqref{critbzero}.\\[0.2cm]
(c) Let $\hat\ell$ be the path constructed in the proof of Lemma~\ref{posf}. Its inter-hyperplane energy is $\alpha(\sqrt{L}-1)^2$, and since each hyperplane carries $\frac12\sqrt{L}$ stretches of length $1$ with alternating signs, its intra-hyperplane energy is $\beta\sqrt{L}(\frac12\sqrt{L}-1)$. Choose $m$ of the $L/4$ pairs $(1,-1)$ and replace them by $(2,-2)$. This adds $2m$ monomers, increases the intra-hyperplane energy by at least $\beta m$, and does not decrease the inter-hyperplane energy, because all the original sites are kept (the original patterns satisfy $\tilde\ell^j=\ell^j$, and reversal maps the original sites of a modified pattern onto themselves). Hence
\be{}
Z^3_{L+2m,\alpha,\beta}\geq\binom{L/4}{m}\,\eee^{\alpha(\sqrt{L}-1)^2+\beta(\frac12L-\sqrt{L})+\beta m}.
\ee
Take $m=xL$ with $x\in(0,\frac14)$ and let $L\to\infty$. With $\mathcal{H}(y)=-y\log y-(1-y)\log(1-y)$ the standard entropy function, this gives
\be{}
\tilde f(\alpha,\beta)\geq\frac{\frac14\mathcal{H}(4x)-(2\alpha+\beta)x-\frac{\beta}{2}}{1+2x}.
\ee
The supremum of $\frac14[\mathcal{H}(y)-(2\alpha+\beta)y]$ over $y\in(0,1)$ equals $\frac14\log(1+\eee^{-2\alpha-\beta})$, attained at $y=(1+\eee^{2\alpha+\beta})^{-1}\leq\frac12$. Taking $x=\frac14y$, we obtain $\tilde f(\alpha,\beta)>0$ when $\log(1+\eee^{-2\alpha-\beta})>2\beta$. (For $\beta=0$, since $1+2x\leq\frac54$, this gives $\tilde f(\alpha,0)\geq\frac15\log(1+\eee^{-2\alpha})$.) The asymptotics follows by solving $\log(1+\eee^{-2\alpha-\beta})=2\beta$ for large $\alpha$.
\end{proof}


\section{Intermezzo: Compactness}
\label{sec:subregions}

\noindent
In this section we identify subregions of $\cQ$ where Assumption~\ref{compactness} is satisfied. 

Recall the balanced matrix $\mathfrak{M}^*_{\alpha,\beta,C}$ defined in \eqref{Mstar} and its symmetric version $\mathfrak{M}^\sharp_{\alpha,\beta,C}=J\mathfrak{M}^*_{\alpha,\beta,C}$ defined in \eqref{Msharp}. The matrix $\mathfrak{M}^*_{\alpha,\beta,C}$ is diagonally similar to $\mathfrak{M}_{\alpha,\beta,C}$, so both have the same convergence parameter $\rho_{\alpha,\beta}(C)$, and by Lemma~\ref{lem:spectral}(ii) the latter equals the spectral radius of $\mathfrak{M}^*_{\alpha,\beta,C}$ when this operator is bounded. Since $J$ is unitary, $\mathfrak{M}^*_{\alpha,\beta,C}$ is Hilbert-Schmidt if and only if $\mathfrak{M}^\sharp_{\alpha,\beta,C}$ is, with the same Hilbert-Schmidt norm. If $\mathfrak{M}^*_{\alpha,\beta,C}$ is Hilbert-Schmidt, then it is a compact operator with a strictly positive kernel. By the Krein-Rutman theorem and its refinement for irreducible compact operators \cite{dP86}, its spectral radius $\rho_{\alpha,\beta}(C)$ is strictly positive and is an eigenvalue with a strictly positive eigenvector. Because the kernel is strictly positive, this eigenvalue is simple and is the only eigenvalue with a positive eigenvector, i.e., Assumption~\ref{compactness} holds. Moreover, if $x$ is a right eigenvector, then $Jx$ is a left eigenvector, because $(\mathfrak M^*_{\alpha,\beta,C})^T=J\mathfrak M^*_{\alpha,\beta,C}J$.

For $b,\alpha\in(0,\infty)$ define
\be{gdef}
g_\alpha(b):=\inf\Big\{\gamma\geq0\colon\,\sum_{N\in\N}\big[\Gamma_b\coth(\tfrac{\alpha}{2})\,\eee^{-\gamma}\big]^N\,
\bE_b\big(\eee^{-\gamma G_N(V)}\ind_{\{V_{N+1}=0\}}\big)<\infty\Big\}.
\ee
In words, $g_\alpha(b)$ is the excess free energy of the two-dimensional IPDSAW with parameter $b$ when $\Gamma_b$ is replaced by $\Gamma_b\coth(\frac{\alpha}{2})$ (compare with \eqref{solgranca}). Note that $g_\alpha(b)=0$ when $\Gamma_b\coth(\frac{\alpha}{2})<1$, and that $g_\alpha(b)\geq\tilde f(b)$.

\begin{lemma}{\bf [Sufficient conditions for Hilbert-Schmidt]}
\label{lem:HS}
$\mathfrak{M}^*_{\alpha,\beta,C}$ is Hilbert-Schmidt in the parameter ranges $\cR_1 \times [0,\infty)$, $\cR_2 \times [0,\infty)$ and $\cR_3 \times R_{\alpha,\beta}$ (for a suitable $\delta_{\alpha,\beta}>0$), where
\be{}
\begin{aligned}
\cR_1 &= \big\{(\alpha,\beta) \in \cQ\colon\,\beta > \beta_c^*\big\},\\
\cR_2 &= \big\{(\alpha,\beta) \in \cQ\colon\,\alpha > \log(1+\sqrt{2}),\,\Gamma_{2\beta}\coth(\tfrac{\alpha}{2})<1\big\},\\
\cR_3 &= \big\{(\alpha,\beta) \in \cQ\colon\,\alpha > \log(1+\sqrt{2}),\, 2\tilde{f}(\alpha,\beta) > g_\alpha(2\beta)\big\}.
\end{aligned}
\ee
\end{lemma}

\bpr
By the above, it suffices to estimate the Hilbert-Schmidt norm of $\mathfrak{M}^\sharp_{\alpha,\beta,C}$. For $\alpha,C \in [0,\infty)$, estimate
\be{}
\sum_{\ell,\ell'\in\Omega} \mathfrak{M}^\sharp_{\alpha,\beta,C}(\ell,\ell')^2
= \left(\frac{c_\beta}{\eee^{\alpha}}\right)^2\,\sum_{\ell,\ell'\in\Omega} w(\ell)\, \eee^{-C|\ell|}
\,\eee^{-\alpha |S(\ell) \Delta\,S(\ell')|}\, w(\ell')\, \eee^{-C|\ell'|}
\leq \left(\frac{c_\beta}{\eee^{\alpha}} \sum_{\ell \in \Omega} w(\ell)\right)^2.
\ee
Estimate the sum under the square by
\be{}
\sum_{N \in \N} \Gamma_\beta^N \sum_{\ell \in \Omega\colon N_\ell = N} P_\beta(\ell) \leq \sum_{N \in \N} \Gamma_\beta^N,
\ee
which is finite when $\Gamma_\beta < 1$. Since $\beta_c^*$ is the unique solution of the equation $\Gamma_\beta =1$, this settles the claim for $\cR_1$ (recall \eqref{cbetadef} and \eqref{Gammabetadef}).

To get the claim for $\cR_2$ and $\cR_3$, we argue as follows. Use $2xy\leq x^2+y^2$ and the symmetry of $\eee^{-\alpha|S(\ell)\Delta S(\ell')|}$ to estimate
\begin{equation}
\label{secauchy}
\left(\frac{c_\beta}{\eee^{\alpha}}\right)^{-2}\, \sum_{\ell,\ell' \in \Omega} \mathfrak{M}^\sharp_{\alpha,\beta,C}(\ell,\ell')^2
\leq \sum_{\ell \in \Omega} w(\ell)^2\, \eee^{-2C|\ell|}  \sum_{\ell'\in \Omega} \eee^{-\alpha |S(\ell) \Delta\,S(\ell')|}.
\end{equation}
Recall \eqref{defpbl} to note that
\be{}
w(\ell)^2 = (\Gamma_\beta^2)^{N_\ell} P_\beta(\ell)^2 = \frac{c_{2\beta}}{c_\beta^2}\, \Gamma_{2 \beta}^{N_\ell} P_{2\beta}(\ell).
\ee
For $\alpha>\log(1+\sqrt{2})$, Lemma~\ref{entropy} bounds the inner sum in \eqref{secauchy} by $B_\alpha\coth(\frac{\alpha}{2})^{N_\ell}$, so that
\begin{equation}
\label{sefoll}
\sum_{\ell,\ell' \in \Omega} \mathfrak{M}^\sharp_{\alpha,\beta,C}(\ell,\ell')^2
\leq \frac{c_{2\beta}B_\alpha}{\eee^{2\alpha}} \sum_{N \in \N} \big[\Gamma_{2\beta}\coth(\tfrac{\alpha}{2})\, \eee^{-2C}\big]^N \,
\bE_{2\beta}\big(\eee^{-2C G_N(V)} \ind_{\{V_{N+1}=0\}}\big).
\end{equation}
The right-hand side is finite for every $C\geq0$ when $\Gamma_{2\beta}\coth(\frac{\alpha}{2})<1$, which settles the claim for $\cR_2$. In general, it is finite when $2C>g_\alpha(2\beta)$ (recall \eqref{gdef}). Hence, if $2\tilde f(\alpha,\beta)>g_\alpha(2\beta)$, then there exists a $\delta_{\alpha,\beta}>0$ such that this condition is met for all $C\in(\tilde f(\alpha,\beta)-\delta_{\alpha,\beta},\infty)$, which settles the claim for $\cR_3$.
\epr

\begin{remark}{\bf [Bounds on subregions]}
{\rm The lower boundary $\beta_2(\alpha)$ of $\cR_2$ is given by $\Gamma_{2\beta_2(\alpha)}=\tanh(\frac{\alpha}{2})$. It decreases from $\beta_2(\log(1+\sqrt2))=\log(1+\sqrt{2})\approx0.881$ (indeed, $\Gamma_{2\beta}=\tanh(\frac{\alpha}{2})=\sqrt2-1$ when $\alpha=\beta=\log(1+\sqrt2)$) to $\frac12\beta_c^*\approx0.609$ as $\alpha\to\infty$ (see Fig.~\ref{Fig:regions}). By Theorem~\ref{bounds}(a), $\cR_2\subset\cC$ for $\alpha\geq2.55$ (numerically, $U(\alpha)=\beta_2(\alpha)$ at $\alpha\approx2.54$), while for smaller $\alpha$ the region $\cR_2$ may contain part of the critical curve. Since $\beta \mapsto \tilde{f}(\beta)$ is convex on $[0,\beta^*_c]$ with $\tilde{f}(\beta^*_c) = 0$, we have $2\tilde{f}(\tfrac12\beta^*_c) \leq \tilde{f}(0)$. Thus the dotted curve in Fig.~\ref{Fig:phase-diag} reaches height $\tfrac12\beta^*_c$ at some $\alpha\leq\tilde f(0)$, and lies below this height for larger $\alpha$. In particular, the horizontal line segment $(\tilde{f}(0),\infty) \times \{\tfrac12\beta^*_c\}$ lies inside $\cE_1 \cup \cC$.}\hfill$\spadesuit$
\end{remark}

Combining Lemma~\ref{lem:HS} with Lemma~\ref{lem:crossing}, we obtain the following.

\begin{corollary}{\bf [Free energy versus principal eigenvalue]}
\label{cor:HS}
\begin{enumerate}
\item[(a)]
For every $(\alpha,\beta)\in\cR_1\cup\cR_2$, $\tilde f(\alpha,\beta)=s(\alpha,\beta)$ and $\rho_{\alpha,\beta}(C)<\infty$ for all $C\in[0,\infty)$. If, moreover, $(\alpha,\beta)\in\cE$, then $\tilde f(\alpha,\beta)$ is the unique solution $C$ of the equation $\rho_{\alpha,\beta}(C)=1$.
\item[(b)]
Subject to Assumption~\ref{compactness}(b), the same conclusions hold for every $(\alpha,\beta)\in\cE_1$, with $C\in[0,\infty)$ replaced by $C\in R_{\alpha,\beta}$.
\item[(c)]
If $(\alpha,\beta_c(\alpha))\in\cR_1\cup\cR_2$, then $\beta_c(\alpha)$ is the unique solution $\beta$ of the equation $\rho_{\alpha,\beta}(0)=1$.
\end{enumerate}
\end{corollary}

\bpr
(a) By Lemma~\ref{lem:HS}, $\mathfrak M^*_{\alpha,\beta,C}$ is Hilbert-Schmidt, and hence bounded, for every $C\in[0,\infty)$, so that $\rho_{\alpha,\beta}(C)\leq\Lambda_{\alpha,\beta}(C)<\infty$ by Lemma~\ref{lem:spectral}(ii). On $\cR_1$ we have $\tilde f(\beta)=0\leq\alpha$, and on $\cR_2$ we have $\alpha>\log(1+\sqrt2)=\tilde f(0)\geq\tilde f(\beta)$. Hence Lemma~\ref{lem:crossing}(ii) applies with $C_0=0$ and gives $\tilde f(\alpha,\beta)=s(\alpha,\beta)$. If $(\alpha,\beta)\in\cE$, then $s(\alpha,\beta)>0$ lies in the interior of $[0,\infty)$, and Lemma~\ref{lem:crossing}(iii) applies.\\[0.2cm]
(b) Let $(\alpha,\beta)\in\cE_1$. By Assumption~\ref{compactness}(b), $\mathfrak M^*_{\alpha,\beta,C}$ is bounded for $C\in R_{\alpha,\beta}$, and $\alpha>2\tilde f(\beta)\geq\tilde f(\beta)$. Apply Lemma~\ref{lem:crossing}(ii) with $C_0=\max\{\tilde f(\alpha,\beta)-\delta_{\alpha,\beta},0\}<\tilde f(\alpha,\beta)$, and then Lemma~\ref{lem:crossing}(iii).\\[0.2cm]
(c) Since $\cR_1$ and $\cR_2$ are open, there is an $\eta\in(0,\beta_c(\alpha))$ such that $(\alpha,\beta)\in\cR_1\cup\cR_2$ for all $\beta\in[\beta_c(\alpha)-\eta,\beta_c(\alpha)]$. By (a), the conditions of Lemma~\ref{lem:crossing}(v) are met.
\epr


\section{Proofs: Properties of the phases}
\label{sec:characpd}

\noindent
In this section we prove Theorems~\ref{critcurviden}--\ref{uniqueness-of-nu} by analysing the variational formulas \eqref{Skvarfor}--\eqref{varforeq} in Theorem~\ref{varforexcess}.

\begin{proof}[Proof of Theorem~\ref{critcurviden}]
Part (a) is Lemma~\ref{lem:crossing}(iv), Part (b) is Corollary~\ref{cor:HS}(b), Part (c) is Lemma~\ref{lem:crossing}(v) combined with Corollary~\ref{cor:HS}(b),(c). (If $0\in R_{\alpha,\beta}$, then $\rho_{\alpha,\beta}(0)\leq\Lambda_{\alpha,\beta}(0)<\infty$ by Lemma~\ref{lem:spectral}(ii).) That $\cR_1\cup\cR_2$ contains $(\alpha,\beta_c(\alpha))$ for $\alpha\in[0,\alpha_1)$ is shown in Step 5 of the proof of Theorem~\ref{order}(c).
\end{proof}

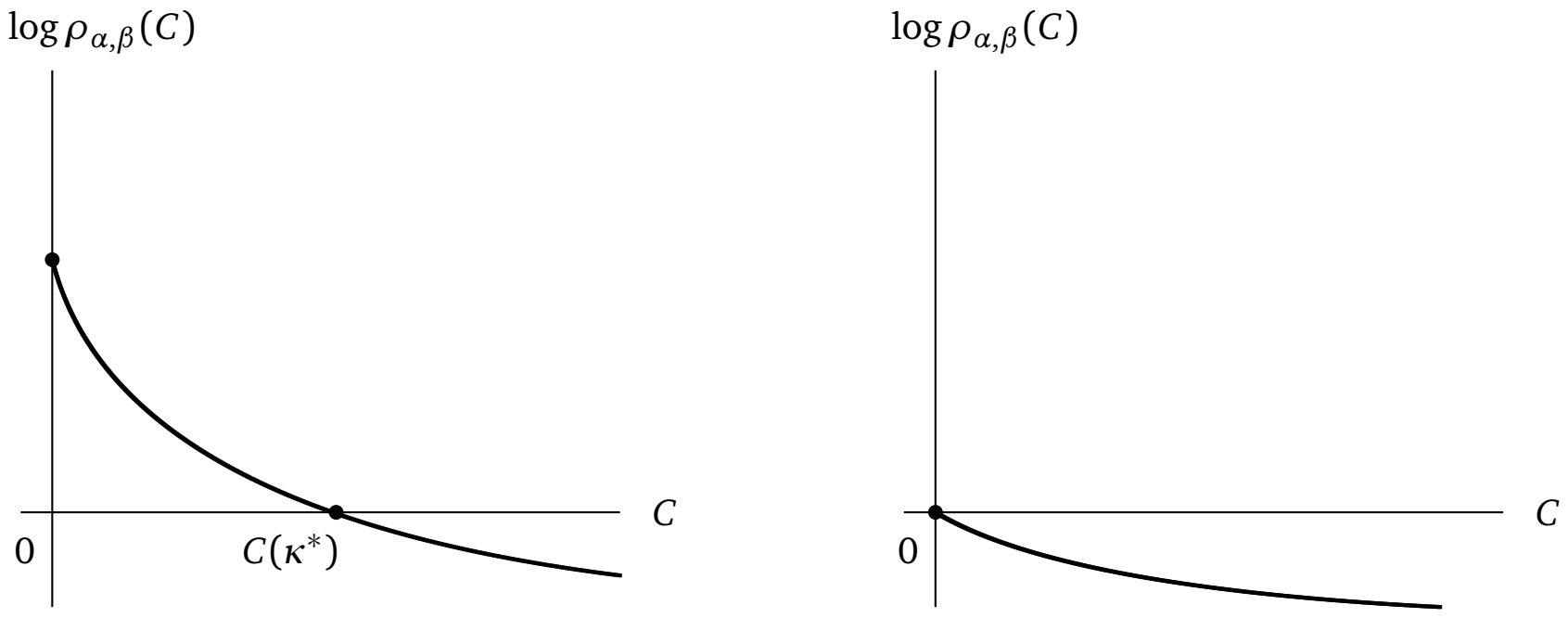
\begin{figure}[htbp]
\vspace{-1cm}
\begin{center}
\setlength{\unitlength}{0.45cm}
\begin{picture}(12,12)(7,-1)
\put(-.5,0){\line(6,0){9.5}}
\put(0,-1.5){\line(0,7){8.5}}
{\thicklines
\qbezier(0,4)(1,0)(9,-1)
}
\put(-.6,-.8){$0$}
\put(9.5,-0.2){$C$}
\put(3.0,-.8){$C(\kappa^*)$}
\put(-.7,7.5){$\log\rho_{\alpha,\beta}(C)$}
\put(4.5,0){\circle*{.2}}
\put(0,4){\circle*{.2}}
\put(13.5,0){\line(6,0){9.5}}
\put(14,-1.5){\line(0,7){8.5}}
{\thicklines
\qbezier(14,0)(16,-1.2)(22,-1.5)
}
\put(13.4,-.8){$0$}
\put(23.5,-0.2){$C$}
\put(13.3,7.5){$\log\rho_{\alpha,\beta}(C)$}
\put(14,0){\circle*{.2}}
\end{picture}
\vspace{0.5cm}
\end{center}
\caption{Picture of $C \mapsto \log \rho_{\alpha,\beta}(C)$ on $[0,\infty)$ (recall Fig.~\ref{Fig:phase-diag}). \emph{Left:} $(\alpha,\beta) \in \cE_1$. The curve crosses the horizontal axis at $C=C(\kappa^*)$. The slope at this crossing equals $-1/\kappa^*$. (In view of Assumption~\ref{compactness}, the curve is only guaranteed to be defined on $R_{\alpha,\beta}$, i.e., to the right of a point slightly to the left of $C(\kappa^*)$.) \emph{Right:} $(\alpha,\beta) \in \partial \cC$. The phase transition corresponds to $C(\kappa^*)=0$. The curve starts at $C=0$ because $\rho_{\alpha,\beta}(C)=\infty$ for $C<0$, and its right slope at $C=0$ equals $-1/\kappa^*_{\alpha,\beta_c(\alpha)}$. By Theorem~\ref{order}, this slope is finite (first-order phase transition) at least when $(\alpha,\beta_c(\alpha))\in\cR_1\cup\cR_2$.}
\label{Fig:rhoC}
\end{figure}

In Steps 1--5 below we identify the maximisers of the variational formula by a Lagrange-multiplier computation. This computation is formal, but it explains how the principal eigenvalue and its eigenvectors enter, and it leads to the formulas \eqref{valofnu}--\eqref{Calpha} used later. Fig.~\ref{Fig:rhoC} illustrates the computations and indicates what happens at the critical curve. The proof of Theorem~\ref{uniqueness-of-nu} is given at the end of this section. Throughout, the supremum in \eqref{Skvarfor} is taken over all $\nu\in\tilde{\mathcal P}(\Omega\times\Omega)$ with $\sum_\ell\bar\nu(\ell)|\ell|=1/\kappa$ (not only the finitely supported ones), as in Theorem~\ref{uniqueness-of-nu}, with $\cL_{\alpha,\beta}(\nu)\in[-\infty,\infty)$ defined by \eqref{Lnu}.

\bpr
Throughout the proof we assume that $(\alpha,\beta) \in \cE_1 \cup \cC$ (recall Fig.~\ref{Fig:phase-diag} and Definitions~\ref{phase transition three}--\ref{sub phase transition}). Write \eqref{Skvarfor} as
\be{formvar}
S_{\alpha,\beta}(\kappa)
= \sup_{\nu\in \tilde{\mathcal{P}}(\Omega\times \Omega)\colon\,
\sum_{\ell\in \Omega} |\ell | \bar\nu(\ell) = \frac{1}{\kappa}}
\cL_{\alpha,\beta}(\nu)
\ee
with $\cL_{\alpha,\beta}$ as in \eqref{Lnu}.

\medskip\noindent
{\bf 1.}
Computing the supremum in the right-hand side in \eqref{formvar} requires introducing Lagrange multipliers to take into account the conditions:
\begin{enumerate}
\item[(1)]
$\nu$ is a probability measure, i.e., $\sum_{\ell, \ell'\in \Omega} \nu(\ell, \ell') = 1$.
\item[(2)]
$\nu\in \tilde{\mathcal{P}}(\Omega\times \Omega)$, i.e., $\bar\nu_1 = \bar\nu_2$ with $\bar \nu_1(\ell) = \sum_{\ell'\in \Omega} \nu(\ell, \ell')$ and $\bar \nu_2(\ell') = \sum_{\ell\in \Omega} \nu(\ell, \ell')$ the left and right marginal.
\item[(3)]
$\sum_{\ell \in \Omega} |\ell| \bar \nu_1(\ell) = \frac{1}{\kappa}$.
\end{enumerate}
For $A,C \in \R$ and $(B_{\ell})_{\ell\in \Omega} \in \R^\Omega$, define the Lagrangian
\be{defLhat}
\widehat\cL_{\alpha,\beta}(\nu):=\cL_{\alpha,\beta}(\nu)-A\sum_{\ell, \ell'\in \Omega} \nu(\ell, \ell')
- \sum_{\ell\in \Omega} B_\ell\,  \big[\bar \nu_1(\ell)-\bar \nu_2(\ell)\big]
- C \sum_{\ell\in \Omega} |\ell| \bar \nu_1(\ell),
\ee
and solve the equation
\be{derpart}
\frac{\partial \widehat\cL_{\alpha,\beta}(\nu)}{\partial \nu(\ell, \ell')} = 0, \qquad \ell,\ell' \in \Omega.
\ee
This yields that the maximiser of \eqref{formvar} is
\be{formofnu}
\nu(\ell,\ell') = \eee^{-A-B_\ell}\, \bar \nu_1(\ell) \, \mathfrak{M}_{\alpha,\beta,C}(\ell,\ell')\,
\eee^{B_{\ell'}}, \qquad \ell, \ell' \in \Omega,
\ee
with $\mathfrak{M}_{\alpha,\beta,C}$ the matrix defined in \eqref{Mfrakdef}, where the Lagrange multipliers $A,(B_\ell)_{\ell\in\Omega},C$ are to be chosen such that the constraints in (1), (2) and (3) are met. Recall from \eqref{Tbds} that all entries of $T_{\alpha,\beta}$ lie in $(0,1]$.

\medskip\noindent
{\bf 2.}
Fix $(\alpha,\beta) \in \cE_1 \cup \cC$. For $C \in \R$, let $\rho_{\alpha,\beta}(C)$ denote the convergence parameter of $\mathfrak{M}_{\alpha,\beta,C}$ defined in \eqref{RR}, and let $\cD_{\alpha,\beta}=\{C\in\R\colon\,\rho_{\alpha,\beta}(C)<\infty\}$ be its domain.

\begin{lemma}{\bf [Principal eigenvalue]}
\label{rhoprop}
Fix $(\alpha,\beta) \in \cE_1 \cup \cC$.\\
(a) $C \mapsto \log \rho_{\alpha,\beta}(C)$ is non-increasing and convex on $\cD_{\alpha,\beta}$, and continuous on the interior of $\cD_{\alpha,\beta}$.\\
(b) Subject to Assumption~\ref{compactness}, $\rho_{\alpha,\beta}(C)$ is the unique principal eigenvalue of $\mathfrak{M}_{\alpha,\beta,C}$ for every $C \in R_{\alpha,\beta}$. If $X_{\alpha,\beta,C}$ and $Y_{\alpha,\beta,C}$ denote the left and right eigenvector of $\mathfrak{M}_{\alpha,\beta,C}$ associated with $\rho_{\alpha,\beta}(C)$, then these are strictly positive and can be normalised such that
\be{}
\label{norm}
\sum_{\ell \in \Omega} X_{\alpha,\beta,C}(\ell)\,Y_{\alpha,\beta,C}(\ell) = 1.
\ee
(c) Subject to Assumption~\ref{compactness}, $C \mapsto \log \rho_{\alpha,\beta}(C)$ is strictly decreasing and strictly convex on $R_{\alpha,\beta}$, and analytic on the interior of $R_{\alpha,\beta}$.
\end{lemma}

\begin{proof}
(a) Monotonicity was noted below \eqref{RR}, and convexity is part of Lemma~\ref{lem:spectral}(i). Continuity on the interior follows from convexity.\\
(b) The claim follows from Assumption~\ref{compactness}.\\
(c) The claim follows from the perturbation analysis in \cite[Lemma 1.3]{CR73}: uniqueness of $\rho_{\alpha,\beta}(C)$ and analyticity of the elements of $\mathfrak{M}_{\alpha,\beta,C}$ implies analyticity of $\rho_{\alpha,\beta}(C)$. We know from Part (a) that $C \mapsto \log \rho_{\alpha,\beta}(C)$ is convex. By standard perturbation theory, its second derivative at $C$ equals the asymptotic variance of $\sum_{j=1}^n|\ell^j|$ under the stationary Markov chain with transition matrix
\begin{equation}
\mathfrak M_{\alpha,\beta,C}(\ell,\ell')Y_{\alpha,\beta,C}(\ell')/(\rho_{\alpha,\beta}(C)Y_{\alpha,\beta,C}(\ell)).
\end{equation}
This variance vanishes only if $|\ell|-c=g(\ell)-g(\ell')$ for some $c\in\R$, some function $g$ and all $\ell,\ell'\in\Omega$ (all transitions have positive probability). Taking $\ell'=\ell$ shows that this would force $|\ell|=c$ for all $\ell$, which is absurd. Hence analyticity implies strict convexity. Strict monotonicity was noted below \eqref{RR}.
\end{proof}

\medskip\noindent
{\bf 3.}
Pick $\eee^{-A} = 1/\rho_{\alpha,\beta}(C)$ and $\eee^{B_\ell} =Y_{\alpha,\beta,C}(\ell)$ for $\ell \in \Omega$. Then \eqref{formofnu} reads
\be{valofnu}
\nu(\ell,\ell') = \frac{X_{\alpha,\beta,C}(\ell)}{\rho_{\alpha,\beta}(C)}\, \mathfrak{M}_{\alpha,\beta,C}(\ell, \ell')\,Y_{\alpha,\beta,C}(\ell'),
\qquad \ell, \ell'\in \Omega,
\ee
for which $\bar\nu_1(\ell) = X_{\alpha,\beta,C}(\ell)\,Y_{\alpha,\beta,C}(\ell)$ for $\ell \in \Omega$. This expression satisfies the constraints in (1) and (2) for all $C \in R_{\alpha,\beta}$. Moreover, we have
\be{rhoder}
\begin{aligned}
\frac{\ddd}{\ddd C} \log \rho_{\alpha,\beta}(C)
&= \frac{1}{\rho_{\alpha,\beta}(C)}\,\frac{\ddd}{\ddd C}\,\rho_{\alpha,\beta}(C)
= \frac{1}{\rho_{\alpha,\beta}(C)} \sum_{\ell,\ell'\in\Omega} X_{\alpha,\beta,C}(\ell)
\left[\frac{\ddd}{\ddd C}\,\mathfrak{M}_{\alpha,\beta,C}(\ell, \ell')\right] Y_{\alpha,\beta,C}(\ell')\\
&= - \frac{1}{\rho_{\alpha,\beta}(C)} \sum_{\ell,\ell'\in\Omega}
|\ell|\, X_{\alpha,\beta,C}(\ell)\,\mathfrak{M}_{\alpha,\beta,C}(\ell, \ell')\,Y_{\alpha,\beta,C}(\ell')
= - \sum_{\ell\in\Omega} |\ell| \bar\nu_1(\ell),
\end{aligned}
\ee
where the second equality uses \eqref{norm}. Hence, in order to satisfy the constraint in (3), we pick $C = C(\kappa)$ with $C(\kappa)$ the solution of the equation
\be{derC}
- \frac{\ddd}{\ddd C} \log \rho_{\alpha,\beta}(C) = \frac{1}{\kappa}.
\ee
By Lemma~\ref{rhoprop}(c), \eqref{derC} has at most one solution in $R_{\alpha,\beta}$. It has one if and only if $1/\kappa$ lies in the range of $C\mapsto-\frac{\ddd}{\ddd C}\log\rho_{\alpha,\beta}(C)$ on $R_{\alpha,\beta}$, which contains $1/\kappa^*_{\alpha,\beta}$ (see \eqref{rhorel} below); below we restrict to such $\kappa$.
By Lemma~\ref{rhoprop} and the implicit function theorem, $\kappa \mapsto C(\kappa)$ is analytic. Substituting \eqref{valofnu} into \eqref{formvar} and \eqref{Lnu}, we find that the excess free energy at fixed $\kappa$ equals
\be{varkappa}
\kappa S_{\alpha,\beta}(\kappa) = \kappa \log \rho_{\alpha,\beta}(C(\kappa)) + C(\kappa).
\ee

\medskip\noindent
{\bf 4.}
Differentiate the right-hand side of \eqref{varkappa} with respect to $\kappa$, to find via \eqref{derC} that the maximiser of \eqref{varfor} is taken at $\kappa=\kappa^*$ with $\kappa^*=\kappa^*_{\alpha,\beta}$ the unique solution of the equation
\be{rhorel}
\rho_{\alpha,\beta}(C(\kappa^*)) = 1.
\ee
Consequently, the excess free energy equals
\be{frel}
\tilde f(\alpha,\beta) = C(\kappa^*_{\alpha,\beta})
\ee
and uniquely solves the equation
\be{fid}
\rho_{\alpha,\beta}(\tilde f(\alpha,\beta)) = 1.
\ee
The associated empirical pair distribution is
\be{}
\nu(\ell,\ell') = X_{\alpha,\beta,C(\kappa^*_{\alpha,\beta})}(\ell)\,
\mathfrak{M}_{\alpha,\beta,C(\kappa^*_{\alpha,\beta})}(\ell,\ell')\,Y_{\alpha,\beta,C(\kappa^*_{\alpha,\beta})}(\ell').
\ee
The critical curve $\alpha \mapsto \beta_c(\alpha)$ corresponds to
\be{critrels}
C(\kappa^*_{\alpha,\beta_c(\alpha)}) = 0, \qquad \rho_{\alpha,\beta_c(\alpha)}(0) = 1, \qquad
\left[- \frac{\ddd}{\ddd C} \log \rho_{\alpha,\beta_c(\alpha)}(C)\right]_{C=0} = \frac{1}{\kappa_{\alpha,\beta_c(\alpha)}^*},
\ee
where the derivative at $C=0$ is a right derivative (recall Theorem~\ref{order}(a)).

\medskip\noindent
{\bf 5.}
Differentiating \eqref{fid} with respect to $\beta$, we get
\be{}
\left[\frac{\ddd\rho_{\alpha,\beta}(C)}{\ddd\beta}\right]_{C=\tilde f(\alpha,\beta)}
 + \left[\frac{\ddd\rho_{\alpha,\beta}(C)}{\ddd C}\right]_{C=\tilde f(\alpha,\beta)}\,
 \frac{\ddd\tilde f(\alpha,\beta)}{\ddd\beta} = 0.
\ee
Letting $\beta \uparrow \beta_c(\alpha)$, we get with the help of \eqref{critrels} that
\be{}
\left[\frac{\ddd \tilde f(\alpha,\beta)}{\ddd\beta}\right]_{\beta=\beta_c(\alpha)}
= - C_\alpha \kappa_{\alpha,\beta_c(\alpha)}^*
\ee
(as a left derivative) with
\be{}
C_\alpha = \lim_{\beta \uparrow \beta_c(\alpha)} \left[-\frac{\ddd\rho_{\alpha,\beta}(0)}{\ddd\beta}\right] \in [1,\infty].
\ee
Repeating the computation in \eqref{rhoder}, but now for the derivative with respect to $\beta$ rather than $C$, and using once more   \eqref{critrels}, we get
\be{Crepr}
C_\alpha = \sum_{\ell,\ell'\in\Omega} X_{\alpha,\beta,0}(\ell)
\left[-\frac{\ddd}{\ddd \beta}\,\mathfrak{M}_{\alpha,\beta,0}(\ell, \ell')\right]_{\beta=\beta_c(\alpha)} Y_{\alpha,\beta,0}(\ell'),
\ee
where $\mathfrak{M}_{\alpha,\beta,0}(\ell, \ell') = T_{\alpha,\beta}(\ell,\ell')$. By \eqref{Texpl},
\be{}
\frac{\ddd}{\ddd\beta} T_{\alpha,\beta}(\ell,\ell')
= -\big(|\ell'|-H(\ell')\big)\,T_{\alpha,\beta}(\ell,\ell'),
\ee
where $|\ell'|-H(\ell')=N_{\ell'}+\Sigma(\ell')$ with $\Sigma(\ell)=\tfrac12\sum_{i=0}^{N_\ell}|\ell_i+\ell_{i+1}|$ (recall \eqref{usualtrans}). Note that the factor $c_\beta$ cancels. Substitution into \eqref{Crepr} yields
\be{Calpha}
C_\alpha = \sum_{\ell\in\Omega} \big(|\ell|-H(\ell)\big)\, \bar\nu(\ell),
\ee
with $\bar\nu(\ell) = X_{\alpha,\beta_c(\alpha),0}(\ell)\,Y_{\alpha,\beta_c(\alpha),0}(\ell)$ the marginal at criticality. Thus $C_\alpha$ is the mean energy deficit per hyperplane at criticality. Since $1\leq N_\ell\leq|\ell|-H(\ell)\leq|\ell|$, we have $1\leq C_\alpha\leq\sum_{\ell}|\ell|\,\bar\nu(\ell)=1/\kappa^*_{\alpha,\beta_c(\alpha)}$.
\epr

\begin{remark}{\bf [Order of phase transition]}
{\rm As mentioned in Section \ref{sec:disc}, item 4, there are two options (see Fig.~\ref{Fig:rhoC}):
\begin{itemize}
\item[(i)]
If $\kappa^*_{\alpha,\beta_c(\alpha)} > 0$, then $C_\alpha$ lies between $1$ and $1/\kappa^*_{\alpha,\beta_c(\alpha)}$, so that $C_\alpha\kappa^*_{\alpha,\beta_c(\alpha)}\in[\kappa^*_{\alpha,\beta_c(\alpha)},1]$ and the left derivative of $\beta\mapsto\tilde f(\alpha,\beta)$ at $\beta_c(\alpha)$ is strictly negative, i.e., the phase transition is of first order.
\item[(ii)]
If $\kappa^*_{\alpha,\beta_c(\alpha)} = 0$, then the left derivative vanishes provided $\lim_{\beta\uparrow\beta_c(\alpha)}\kappa^*_{\alpha,\beta}\,C_{\alpha,\beta}=0$, with $C_{\alpha,\beta}$ the analogue of \eqref{Calpha} at $(\alpha,\beta)$, and the phase transition is of higher order.
\end{itemize}
Theorem~\ref{order}, proved in Section~\ref{sec:order}, shows that option (i) applies whenever $(\alpha,\beta_c(\alpha))\in\cR_1\cup\cR_2$. We expect it to apply everywhere on the critical curve.}\hfill$\spadesuit$
\end{remark}


\begin{proof}[Proof of Theorem~\ref{uniqueness-of-nu}]
Fix $(\alpha,\beta)\in\cE_1$, and let $C\in R_{\alpha,\beta}$. By Assumption~\ref{compactness}(b), $\mathfrak M^*=\mathfrak M^*_{\alpha,\beta,C}$ has the principal eigenvalue $\rho=\rho_{\alpha,\beta}(C)$ with a strictly positive eigenvector $x\in\ell^2(\Omega)$, $\|x\|=1$, and $Jx$ is a left eigenvector (see Section~\ref{sec:subregions}). Put $X=DJx$ and $Y=D^{-1}x$, with $D$ as in \eqref{balanced}. These are left and right eigenvectors of $\mathfrak M=\mathfrak M_{\alpha,\beta,C}$, with $0<\sum_\ell X(\ell)Y(\ell)=\langle Jx,x\rangle\leq1$, and we normalise them as in \eqref{norm}. Then
\be{hPdef}
P_C(\ell,\ell'):=\frac{\mathfrak M(\ell,\ell')\,Y(\ell')}{\rho\,Y(\ell)},\qquad \ell,\ell'\in\Omega,
\ee
is an irreducible stochastic matrix with invariant probability distribution $\pi_C=XY$, hence positive recurrent, and $\pi_C$ is its unique invariant distribution. Note that $\nu_C:=\pi_C\otimes P_C$ is the measure in \eqref{valofnu}.

We claim that $|\log Y(\ell)|\leq c\,(1+|\ell|)$ for some $c<\infty$. Indeed, $x(\ell)\leq\|x\|=1$, while $x(\ell)\geq\rho^{-1}\mathfrak M^*(\ell,\ell_0)\,x(\ell_0)$ for a fixed $\ell_0\in\Omega$, and both $\mathfrak M^*(\ell,\ell_0)$ and $D(\ell,\ell)$ lie between $\eee^{-c'(1+|\ell|)}$ and $\eee^{c'(1+|\ell|)}$ by \eqref{Tbds}, \eqref{wident} and $|S(\tilde\ell)\Delta S(\ell_0)|\leq|\ell|+|\ell_0|$. Consequently, for every $\nu\in\tilde{\mathcal P}(\Omega\times\Omega)$ with $m(\nu)=\sum_\ell\bar\nu(\ell)|\ell|<\infty$, the identity $\mathfrak M(\ell,\ell')=\rho\,P_C(\ell,\ell')\,Y(\ell)/Y(\ell')$ gives, as in \eqref{varrep},
\be{Gibbsid}
\cL_{\alpha,\beta}(\nu)-C\,m(\nu)=\log\rho-\sum_{\ell\in\Omega}\bar\nu(\ell)\,h\big(\nu(\ell,\cdot)/\bar\nu(\ell)\,\big|\,P_C(\ell,\cdot)\big),
\ee
where $h(\cdot|\cdot)$ denotes relative entropy and we use that $\sum_{\ell,\ell'}\nu(\ell,\ell')[\log Y(\ell)-\log Y(\ell')]=0$ because the two marginals of $\nu$ coincide and $\sum_\ell\bar\nu(\ell)|\log Y(\ell)|<\infty$. The sum in \eqref{Gibbsid} is non-negative, and vanishes if and only if $\nu=\bar\nu\otimes P_C$. Since the two marginals of $\nu$ coincide, the latter forces $\bar\nu$ to be invariant for $P_C$, i.e., $\nu=\nu_C$. Hence
\be{Gibbsmax}
\cL_{\alpha,\beta}(\nu)-C\,m(\nu)\leq\log\rho_{\alpha,\beta}(C), \quad\text{with equality if and only if } \nu=\nu_C.
\ee
Moreover, $m(\nu_C)=-\frac{\ddd}{\ddd C}\log\rho_{\alpha,\beta}(C)$ by \eqref{rhoder}.

\medskip\noindent
(1) Let $\kappa\in(0,1]$ be such that $1/\kappa$ lies in the range of $C\mapsto-\frac{\ddd}{\ddd C}\log\rho_{\alpha,\beta}(C)$ on $R_{\alpha,\beta}$, and let $C=C(\kappa)$ be the unique solution of \eqref{derC}. Then $m(\nu_C)=1/\kappa$, and \eqref{Gibbsmax} shows that $\cL_{\alpha,\beta}(\nu)\leq\log\rho_{\alpha,\beta}(C)+C/\kappa=\cL_{\alpha,\beta}(\nu_C)$ for every $\nu$ with $m(\nu)=1/\kappa$, with equality if and only if $\nu=\nu_C$. Hence $\nu^*_\kappa=\nu_{C(\kappa)}$ is the unique maximiser.

\medskip\noindent
(2) By Theorem~\ref{critcurviden}(b), $F:=\tilde f(\alpha,\beta)$ lies in the open set $R_{\alpha,\beta}$ and satisfies $\rho_{\alpha,\beta}(F)=1$. Put $\kappa^*_{\alpha,\beta}:=1/m(\nu_F)\in(0,1]$, and note that $\kappa^*_{\alpha,\beta}S_{\alpha,\beta}(\kappa^*_{\alpha,\beta})=\kappa^*_{\alpha,\beta}\cL_{\alpha,\beta}(\nu_F)=F$ by \eqref{Gibbsmax}. For $\kappa\in(0,1]$, \eqref{Gibbsmax} gives $\kappa S_{\alpha,\beta}(\kappa)\leq\varphi_\kappa(C):=\kappa\log\rho_{\alpha,\beta}(C)+C$ for every $C\in R_{\alpha,\beta}$. The function $\varphi_\kappa$ is differentiable on $R_{\alpha,\beta}$ with $\varphi_\kappa(F)=F$ and $\varphi_\kappa'(F)=1-\kappa\,m(\nu_F)=1-\kappa/\kappa^*_{\alpha,\beta}$. Hence, if $\kappa\neq\kappa^*_{\alpha,\beta}$, then $\inf_{C\in R_{\alpha,\beta}}\varphi_\kappa(C)<F$, and so $\kappa S_{\alpha,\beta}(\kappa)<F$. Consequently, the supremum over $\kappa$ in \eqref{varfor} equals $F$ and is attained uniquely at $\kappa^*_{\alpha,\beta}$, in agreement with \eqref{rhorel}--\eqref{frel}.
\end{proof}


\section{Proofs: Order of the phase transition}
\label{sec:order}

\noindent
In this section we prove Theorem~\ref{order}. The key input is the following lower bound on the energy deficit $|\ell|-H(\ell)$ of a single pattern, which appears in the exponent of \eqref{wident}.

\begin{lemma}{\bf [Energy deficit]}
\label{deficit}
For every $\ell\in\Omega$, $|\ell|-H(\ell)\geq\sqrt{|\ell|}$. Consequently, for every $\beta>\beta_c^*$ and $k\in\N_0$,
\be{moments}
\sum_{\ell\in\Omega}|\ell|^k\,\eee^{-\beta(|\ell|-H(\ell))}=\sum_{t\in\N}t^k\,\tilde Z^2_{t,\beta}<\infty .
\ee
\end{lemma}

\bpr
Let $\ell\in\cL_{N,t}$, and put $\Sigma(\ell)=\frac12\sum_{i=0}^N|\ell_i+\ell_{i+1}|$, so that $t-H(\ell)=N+\Sigma(\ell)$ by \eqref{usualtrans}. Since $\ell_0=0$, we have $\ell_j=\sum_{i=0}^{j-1}(-1)^{j-1-i}(\ell_i+\ell_{i+1})$ for $1\leq j\leq N$, hence $A:=\max_j|\ell_j|\leq2\Sigma(\ell)$. Moreover, $t=N+\sum_j|\ell_j|\leq N(1+A)$. Therefore
\be{}
(t-H(\ell))^2\geq\big(N+\tfrac12A\big)^2\geq N^2+NA\geq N+NA\geq t .
\ee
For the second claim, pick $\beta'\in(\beta_c^*,\beta)$. Then, by \eqref{wident} and the first claim,
\be{}
\sum_{\ell\in\Omega}|\ell|^k\,\eee^{-\beta(|\ell|-H(\ell))}\leq\sup_{t\in\N}\big(t^k\,\eee^{-(\beta-\beta')\sqrt t}\big)\sum_{\ell\in\Omega}\eee^{-\beta'(|\ell|-H(\ell))},
\ee
and $\sum_{\ell\in\Omega}\eee^{-\beta'(|\ell|-H(\ell))}=\Phi_{\beta'}(0)=c_{\beta'}\sum_{N\in\N}\Gamma_{\beta'}^N\bP_{\beta'}(V_{N+1}=0)<\infty$ by \eqref{critbzero}, because $\Gamma_{\beta'}<1$.
\epr

\begin{proof}[Proof of Theorem~\ref{order}(a)]
For even $N\in\N$, let $\ell^{(N)}:=(N,-N,N,\dots,-N)\in\cL_{N,N(N+1)}$. Then $\tilde\ell^{(N)}=\ell^{(N)}$, $|\ell^{(N)}|=N(N+1)$ and $H(\ell^{(N)})=N(N-1)$, so that by \eqref{Texpl}
\be{}
\mathfrak M_{\alpha,\beta,C}(\ell^{(N)},\ell^{(N)})=T_{\alpha,\beta}(\ell^{(N)},\ell^{(N)})\,\eee^{-C|\ell^{(N)}|}=\eee^{-\alpha-2\beta N-CN(N+1)}.
\ee
Since $\mathfrak M^n_{\alpha,\beta,C}(\ell,\ell)\geq\mathfrak M_{\alpha,\beta,C}(\ell,\ell)^n$, \eqref{RR} gives $\rho_{\alpha,\beta}(C)\geq\eee^{-\alpha-2\beta N-CN(N+1)}$ for all even $N$. For $C<0$, the right-hand side tends to infinity as $N\to\infty$.
\end{proof}

\begin{proof}[Proof of Theorem~\ref{order}(b)]
For $\alpha=0$, \eqref{Texpl} gives $T_{0,\beta}(\ell,\ell')=\eee^{-\beta(|\ell'|-H(\ell'))}$, which does not depend on $\ell$. The partition function is the renewal sum in \eqref{partfunvaxis}, and
\be{}
\rho_{0,\beta}(C)=\Phi_\beta(C)=\sum_{\ell\in\Omega}\eee^{-\beta(|\ell|-H(\ell))-C|\ell|}.
\ee
Hence, for $\beta<\beta_c(0)$, $\tilde f(0,\beta)$ is the unique $F>0$ such that $\Phi_\beta(F)=1$. Fix $\beta_1\in(\beta_c^*,\beta_c(0))$. By Lemma~\ref{deficit} and dominated convergence, $(\beta,C)\mapsto\Phi_\beta(C)$ is continuously differentiable on $[\beta_1,\infty)\times[0,\infty)$, with
\be{}
\partial_\beta\Phi_\beta(C)=-\sum_{\ell\in\Omega}\big(|\ell|-H(\ell)\big)\,\eee^{-\beta(|\ell|-H(\ell))-C|\ell|},\qquad
\partial_C\Phi_\beta(C)=-\sum_{\ell\in\Omega}|\ell|\,\eee^{-\beta(|\ell|-H(\ell))-C|\ell|}.
\ee
Since $\partial_C\Phi_\beta<0$, the implicit function theorem gives $\frac{\ddd}{\ddd\beta}\tilde f(0,\beta)=-\partial_\beta\Phi_\beta/\partial_C\Phi_\beta$ at $C=\tilde f(0,\beta)$, for $\beta\in(\beta_1,\beta_c(0))$. Letting $\beta\uparrow\beta_c(0)$, so that $\tilde f(0,\beta)\downarrow0$, we obtain \eqref{slope0}. The quotient lies in $(0,1)$ because $1\leq N_\ell\leq|\ell|-H(\ell)\leq|\ell|$, with strict inequality for some $\ell$. At $\beta=\beta_c(0)$, $\nu^*(\ell):=\eee^{-\beta_c(0)(|\ell|-H(\ell))}$ is a probability distribution on $\Omega$ (because $\Phi_{\beta_c(0)}(0)=1$), and it is the marginal of the critical pair measure. Hence the denominator in \eqref{slope0} equals $\sum_\ell|\ell|\nu^*(\ell)=1/\kappa^*_{0,\beta_c(0)}$. The numerical values were obtained by evaluating $\Phi_\beta(C)$ and its derivatives via the transfer operator of the random walk $V$.
\end{proof}

\begin{proof}[Proof of Theorem~\ref{order}(c)]
Abbreviate $\beta_c=\beta_c(\alpha)$, and suppose that $(\alpha,\beta_c)\in\cR_i$ for some $i\in\{1,2\}$. Since $\cR_i$ is open, there is a $\beta_1<\beta_c$ such that $\{\alpha\}\times U\subset\cR_i$ with $U:=[\beta_1,\beta_c]$. Write $\mathfrak M^*_{\beta,C}=\mathfrak M^*_{\alpha,\beta,C}$, $\mathfrak M^\sharp_{\beta,C}=\mathfrak M^\sharp_{\alpha,\beta,C}$, $\rho_\beta(C)=\rho_{\alpha,\beta}(C)$, and $d(\ell,\ell')=|S(\ell)\Delta S(\ell')|$. The proof uses 5 Steps. It does not rely on Assumption~\ref{compactness}: the spectral properties that are needed follow from Lemma~\ref{lem:HS}, Lemma~\ref{lem:crossing} and Corollary~\ref{cor:HS}.

\medskip\noindent
{\bf 1.} We claim that
\be{weightHS}
K:=\sup_{\beta\in U}\sum_{\ell,\ell'\in\Omega}\big(1+|\ell|+|\ell'|\big)^2\,\mathfrak M^\sharp_{\beta,0}(\ell,\ell')^2<\infty .
\ee
If $\{\alpha\}\times U\subset\cR_1$, then $\mathfrak M^\sharp_{\beta,0}(\ell,\ell')\leq\frac{c_\beta}{\eee^\alpha}\sqrt{w(\ell)w(\ell')}$, so the sum is at most $(\frac{c_\beta}{\eee^\alpha}\sum_\ell(1+|\ell|)^2w(\ell))^2$, which is bounded uniformly in $\beta\in U$ by \eqref{wident} and Lemma~\ref{deficit}. If $\{\alpha\}\times U\subset\cR_2$, then note that $|\ell'|\leq|\ell|+d(\ell,\ell')$ and $|\ell|\leq|\ell'|+d(\ell,\ell')$, and hence
\be{}
(1+|\ell|+|\ell'|)^2\leq4(1+|\ell|)(1+|\ell'|)(1+d(\ell,\ell'))^2 .
\ee
Pick $\alpha'\in(\log(1+\sqrt2),\alpha)$ such that $\Gamma_{2\beta}\coth(\frac{\alpha'}{2})<1$ for all $\beta\in U$, which is possible because $\cR_2$ is open, $U$ is compact and $\beta\mapsto\Gamma_{2\beta}$ is decreasing. Then $(1+d)^2\eee^{-\alpha d}\leq c_{\alpha,\alpha'}\eee^{-\alpha'd}$ for all $d\geq0$. Arguing as in \eqref{secauchy}, with $w(\ell)$ replaced by $(1+|\ell|)w(\ell)$, and using \eqref{entropysum} with $\gamma=\alpha'$, we can bound the sum in \eqref{weightHS} by a constant times
\be{}
\sum_{N\in\N}\big[\Gamma_{2\beta}\coth(\tfrac{\alpha'}{2})\big]^N\,\bE_{2\beta}\Big(\big(1+N+G_N(V)\big)^2\ind_{\{V_{N+1}=0\}}\Big).
\ee
Since $G_N(V)\leq N\max_{1\leq i\leq N}|V_i|$ and $\bE_{2\beta}(\max_{1\leq i\leq N}V_i^2)\leq4\bE_{2\beta}(V_N^2)=O(N)$ by Doob's inequality, the expectation grows at most polynomially in $N$, and the sum is bounded uniformly in $\beta\in U$.

\medskip\noindent
{\bf 2.} For $\beta\in U$ and $C\geq0$, $\mathfrak M^*_{\beta,C}$ is Hilbert-Schmidt (Lemma~\ref{lem:HS}). Let $x=x_{\beta,C}$ be its strictly positive right eigenvector with $\|x\|=1$. As shown in Section~\ref{sec:subregions}, $Jx$ is the corresponding left eigenvector. Since $\mathfrak M_{\beta,C}=D^{-1}\mathfrak M^*_{\beta,C}D$, the vectors $X=DJx$ and $Y=D^{-1}x$ are left and right eigenvectors of $\mathfrak M_{\beta,C}$, and the diagonal factors cancel in the marginal of Section~\ref{sec:characpd}, i.e.,
\be{nubarx}
\bar\nu_{\beta,C}(\ell)=\frac{x(\ell)\,x(\tilde\ell)}{\langle x,Jx\rangle},\qquad\ell\in\Omega .
\ee
From $\rho_\beta(C)x=\mathfrak M^*_{\beta,C}x$ and the Cauchy-Schwarz inequality we get
\be{}
x(\ell)^2\leq\rho_\beta(C)^{-2}\sum_{\ell'\in\Omega}\mathfrak M^*_{\beta,C}(\ell,\ell')^2,\qquad\ell\in\Omega.
\ee
Since $\mathfrak M^*_{\beta,C}(\ell,\ell')=\mathfrak M^\sharp_{\beta,C}(\tilde\ell,\ell')$, $\mathfrak M^\sharp_{\beta,C}\leq\mathfrak M^\sharp_{\beta,0}$ entrywise and $|\tilde\ell|=|\ell|$, \eqref{weightHS} yields $\sum_\ell(1+|\ell|)^2x(\ell)^2\leq\rho_\beta(C)^{-2}K$. By Cauchy-Schwarz, the mean pattern length
\be{mbetaC}
m_\beta(C):=\sum_{\ell\in\Omega}|\ell|\,\bar\nu_{\beta,C}(\ell)\leq\frac{\sum_\ell|\ell|\,x(\ell)^2}{\langle x,Jx\rangle}
\ee
is finite.

\medskip\noindent
{\bf 3.} By \eqref{Mstar} and \eqref{wident},
\be{}
\mathfrak M^*_{\beta,C}(\ell,\ell')=\eee^{-\alpha}\,\eee^{-\frac{\beta}{2}[(|\ell|-H(\ell))+(|\ell'|-H(\ell'))]-\frac{C}{2}(|\ell|+|\ell'|)}\,\eee^{-\frac{\alpha}{2}|S(\tilde\ell)\Delta S(\ell')|}.
\ee
By \eqref{weightHS} and dominated convergence, the map $(\beta,C)\mapsto\mathfrak M^*_{\beta,C}$ from $U\times[0,\infty)$ to the Hilbert-Schmidt operators is continuously differentiable (one-sided at the boundary), with
\be{}
\begin{aligned}
\partial_C\mathfrak M^*_{\beta,C}(\ell,\ell')&=-\tfrac12\big(|\ell|+|\ell'|\big)\,\mathfrak M^*_{\beta,C}(\ell,\ell'),\\
\partial_\beta\mathfrak M^*_{\beta,C}(\ell,\ell')&=-\tfrac12\big[(|\ell|-H(\ell))+(|\ell'|-H(\ell'))\big]\,\mathfrak M^*_{\beta,C}(\ell,\ell').
\end{aligned}
\ee
Since $\rho_\beta(C)$ is a simple isolated eigenvalue, perturbation theory \cite[Lemma 1.3]{CR73} shows that $(\beta,C)\mapsto\rho_\beta(C)$ and $(\beta,C)\mapsto x_{\beta,C}\in\ell^2(\Omega)$ are continuously differentiable on $U\times[0,\infty)$. Moreover,
\be{}
\partial\log\rho_\beta(C)=\frac{\langle Jx,(\partial\mathfrak M^*_{\beta,C})\,x\rangle}{\rho_\beta(C)\,\langle Jx,x\rangle}
\ee
for $\partial\in\{\partial_\beta,\partial_C\}$. Using $\mathfrak M^*x=\rho x$, $(\mathfrak M^*)^TJx=\rho Jx$ and \eqref{nubarx}, we obtain
\be{derivsrho}
\partial_C\log\rho_\beta(C)=-m_\beta(C),\qquad\partial_\beta\log\rho_\beta(C)=-\sum_{\ell\in\Omega}\big(|\ell|-H(\ell)\big)\,\bar\nu_{\beta,C}(\ell)=:-C_{\alpha,\beta}(C).
\ee
Both functions are continuous on $U\times[0,\infty)$; the continuity of $m_\beta(C)$ follows from that of $x_{\beta,C}$ and the uniform bound in Step 2. Note that $1\leq C_{\alpha,\beta}(C)\leq m_\beta(C)$, that $C_{\alpha,\beta_c}(0)=C_\alpha$ (recall \eqref{Calpha}), and that $m_{\beta_c}(0)<\infty$. In accordance with \eqref{critrels}, we put $\kappa^*_{\alpha,\beta_c}:=1/m_{\beta_c}(0)$, the inverse of the mean pattern length under the critical marginal $\bar\nu_{\beta_c,0}$. In particular, $\kappa^*_{\alpha,\beta_c}>0$.

\medskip\noindent
{\bf 4.} Let $\beta\in(\beta_1,\beta_c)$, and put $F=\tilde f(\alpha,\beta)>0$, so that $\rho_\beta(F)=1$ by Corollary~\ref{cor:HS}(a). Since $C\mapsto\log\rho_\beta(C)$ is convex on $[0,\infty)$ with derivative $-m_\beta(C)$, the function $C\mapsto m_\beta(C)$ is non-increasing, and
\be{}
F\,m_\beta(F)\leq\log\rho_\beta(0)-\log\rho_\beta(F)=\log\rho_\beta(0)\leq F\,m_\beta(0).
\ee
Since $\rho_{\beta_c}(0)=1$ by Corollary~\ref{cor:HS}(c), we have $\log\rho_\beta(0)=\int_\beta^{\beta_c}C_{\alpha,b}(0)\,\ddd b$, and so
\be{}
\frac{1}{m_\beta(0)}\int_\beta^{\beta_c}C_{\alpha,b}(0)\,\ddd b\ \leq\ \tilde f(\alpha,\beta)\ \leq\ \frac{1}{m_\beta(F)}\int_\beta^{\beta_c}C_{\alpha,b}(0)\,\ddd b .
\ee
As $\beta\uparrow\beta_c$, we have $F=\tilde f(\alpha,\beta)\downarrow0$, $m_\beta(0)\to m_{\beta_c}(0)$ and $m_\beta(F)\to m_{\beta_c}(0)$ by continuity, and $C_{\alpha,b}(0)\to C_\alpha$. Dividing by $\beta_c-\beta$ gives \eqref{slopealpha}. The value lies in $[\kappa^*_{\alpha,\beta_c},1]$ because $1\leq C_\alpha\leq1/\kappa^*_{\alpha,\beta_c}$. Since $\beta\mapsto\tilde f(\alpha,\beta)$ is convex and vanishes on $[\beta_c,\infty)$, its left derivative at $\beta_c$ equals $-C_\alpha\kappa^*_{\alpha,\beta_c}<0$.

\medskip\noindent
{\bf 5.} Since $\beta_c(0)>\beta_c^*$ (Theorem~\ref{critcurv}(4)) and $\alpha\mapsto\beta_c(\alpha)$ is continuous, there is an $\alpha_1>0$ such that $\beta_c(\alpha)>\beta_c^*$, i.e., $(\alpha,\beta_c(\alpha))\in\cR_1$, for all $\alpha\in[0,\alpha_1)$. Theorem~\ref{bounds}(b) gives $\beta_c(\alpha)>\beta_c^*$ as soon as $\Phi_{\beta_c^*}(\alpha)>\eee^\alpha$, and a numerical evaluation shows that this holds for all $\alpha\leq0.12$.
\end{proof}


\acks{FdH was supported by NWO Gravitation Grant 024.002.003-NETWORKS and by the Alexander von Humboldt Foundation. NP thanks the members of the Centre Henri Lebesgue, funded through grant ANR-11-LABX-0020-01, for creating a stimulating mathematical environment.}


\bibliographystyle{plain}
\bibliography{cnp}


\end{document}